\documentclass[11pt,a4paper]{amsart}
\usepackage[margin=26mm]{geometry}
\usepackage{amsmath,amssymb,amsthm,mathrsfs}
\usepackage{xcolor}
\usepackage[colorlinks=true,linkcolor=blue!50!black,citecolor=blue!50!black,urlcolor=blue!50!black]{hyperref}
\allowdisplaybreaks[2]
\numberwithin{equation}{section}
\newtheorem{theorem}{Theorem}[section]
\newtheorem{proposition}[theorem]{Proposition}
\newtheorem{lemma}[theorem]{Lemma}
\newtheorem{conjecture}{Conjecture}[section]
\newcommand{\tr}{\operatorname{tr}}
\newcommand{\Vol}{\operatorname{Vol}}
\newcommand{\Sn}{\mathbb S}
\newcommand{\dd}{\,\mathrm d}
\title{Second Pinching and Rigidity for Willmore Hypersurfaces in Spheres}
\date{}

\author[Y. H. Zhang]{Yunheng Zhang}
\address{School of Mathematical Sciences, Laboratory of Mathematics and Complex Systems, Beijing Normal University, Beijing 100875, P. R. CHINA.}
\email{yunheng@mail.bnu.edu.cn}

\begin{document}

\begin{abstract}
Let $M^n$ be a closed Willmore hypersurface with constant mean
curvature $H$ and constant scalar curvature in the unit sphere.
Set $\rho^2=S-nH^2$, where $S$ denotes the squared norm of the
second fundamental form. We prove that, for every $n\geq2$, the
conditions $|H|\leq\frac{1}{3\sqrt n}$ and $n\leq\rho^2\leq2n$
force $\rho^2=n$ or $\rho^2=2n$. If $\rho^2=n$, then $M$ is a Willmore torus. If $\rho^2=2n$, then $M$ is a minimal Cartan hypersurface. Under the stronger bound $|H|\leq\frac1{3n}$, $M$ is minimal in both cases. The order
$n^{-1}$ of the mean curvature bound is optimal for minimality.
We also disprove the second gap conjecture of Li and Zhang by
exhibiting a closed isoparametric Willmore hypersurface in
$\Sn^{25}$ with $40<\rho^2<48$.
\end{abstract}
\maketitle

\section{Introduction}

Let $M^n$ be a closed immersed hypersurface in $\Sn^{n+1}$.
Denote its second fundamental form by $h$, its mean curvature by
$H=\frac{1}{n}\tr h$, and its principal curvatures by $\lambda_1,\ldots,\lambda_n$.
Following Li and Zhang~\cite{LZ24}, write
\[
 S=|h|^2,\qquad \bar h=h-HI,\qquad
 \rho^2=S-nH^2=|\bar h|^2.
\]
We identify symmetric bilinear forms with the corresponding self-adjoint
endomorphisms. A hypersurface is Willmore if it is a critical point of
$\int_M\rho^n$. Wang~\cite{Wang98} computed the first variation of the
corresponding M\"obius volume. If $M$ has constant mean curvature (CMC) and
constant scalar curvature, then $\rho^2$ is constant by the Gauss equation
$\operatorname{Scal}_M=n(n-1)+n^2H^2-S$.

Chern~\cite{Chern68} conjectured that, for fixed $n$, the constant values
of $S$ attained by closed minimal hypersurfaces in $\Sn^{n+1}$ form a
discrete set. By Simons' identity~\cite{Simons68}, $S\leq n$ implies
$S\equiv0$ or $S\equiv n$. Chern, do Carmo, and Kobayashi~\cite{CDK70}
and Lawson~\cite{Lawson69} independently characterized the minimal
Clifford hypersurfaces by $S\equiv n$. For constant $S$, Peng and
Terng~\cite{PT83} established a gap above $n$. The sharp second-gap
problem asks whether $S>n$ implies $S\geq2n$.

Li~\cite{Li97} studied rigidity under constant mean or scalar curvature.
Li and Wang~\cite{LW03} gave a M\"obius characterization of hypersurfaces
in space forms with both curvatures constant. For closed Willmore
hypersurfaces in $\Sn^{n+1}$, Li~\cite[Theorem~3]{Li01} proved
\[
 \int_M\rho^n(n-\rho^2)\leq0.
\]
Consequently, if $0\leq\rho^2\leq n$, then either $\rho^2=0$ and $M$ is totally umbilic, or
$\rho^2=n$ and $M$ is one of the Willmore tori
\begin{equation}\label{eq:willmore-products}
 W_{m,n-m}=\Sn^m\!\left(\sqrt{\frac{n-m}{n}}\right)
          \times\Sn^{n-m}\!\left(\sqrt{\frac mn}\right),
 \qquad 1\leq m\leq n-1.
\end{equation}
Guo, Li, and Wang proved the stability of these tori~\cite{GLW01}
and gave a M\"obius characterization~\cite[Theorem~1.1]{GLW09}.
Li~\cite{Li02} extended the integral inequality to higher codimension.

Li~\cite[Theorem~5.1]{Li01} showed that among closed
isoparametric Willmore hypersurfaces, those with two distinct principal
curvatures are the tori in \eqref{eq:willmore-products} and those with
three are the minimal Cartan hypersurfaces with $\rho^2=2n$.
Li and Zhang~\cite{LZ24} proposed the following analogue of the
second-gap conjecture.
\begin{conjecture}\label{L-Z}
For a closed Willmore hypersurface in $\Sn^{n+1}$ with constant
scalar curvature, if $\rho^2>n$, then $\rho^2\geq2n$.
\end{conjecture}
Under the additional CMC assumption, Li and Zhang~\cite[Main Theorem
and Remark~1]{LZ24} proved that $\rho^2=n$ and $M=W_{m,n-m}$ for some
$m$ whenever
\[
 |H|\leq\frac{C}{\sqrt n},\qquad n\leq\rho^2\leq\frac53n,
\]
where $C>0$ is independent of $n$.

Conjecture \ref{L-Z} fails even under the CMC assumption alone. In Proposition~\ref{prop:counterexample} we show that a member
of Nomizu's isoparametric family~\cite{Nomizu73} with multiplicities
$(1,11)$ is Willmore and satisfies $\frac53n<\rho^2<2n$ for $n=24$.
It therefore disproves Conjecture~\ref{L-Z} while lying outside the
pinching interval of Li and Zhang~\cite{LZ24}.

For minimal Willmore hypersurfaces with constant scalar curvature, the Gauss equation implies $S=\rho^2$ is constant, and the Willmore
equation~\cite[Theorem~1]{Li01} gives $\tr h^3=0$. In dimension four, Deng, Gu, and
Wei~\cite{DGW17} proved that every such closed hypersurface is
isoparametric. For $n\geq5$, Cheng, Wei, and Yamashiro~\cite{CWY25}
proved that a complete minimal hypersurface with constant $S>n$ and
constant $\tr h^3$ satisfies $S>1.8252n-0.712898$. In the same
dimensions, Ge, Tan, Yan, and Zhang~\cite{GTYZ25} obtained the
asymptotic lower bound $2n-3+O(n^{-1})$ for closed minimal Willmore
hypersurfaces with constant $S>n$. Their subsequent
theorem~\cite[Theorem~1.1]{GTYZ26} gives the sharp bound $S\geq2n$
and the Cartan equality classification for closed minimal
hypersurfaces with constant $S>n$ and constant $\tr h^3$.

Our first result gives quantitative minimality and endpoint classification.

\begin{theorem}\label{thm:main}
Let $n\geq2$ and let $M^n$ be a closed
Willmore hypersurface with constant mean curvature and constant
scalar curvature in $\Sn^{n+1}$. If
\begin{equation}\label{eq:gamma}
 |H|\leq\frac1{3n},
 \qquad n\leq\rho^2\leq2n,
\end{equation}
then $H=0$, and exactly one of the following holds.
\begin{enumerate}
\item $n$ is even, $\rho^2=n$, and $M$ is the balanced Willmore torus
\[
 \Sn^{\frac{n}{2}}\left(\frac{1}{\sqrt2}\right)\times\Sn^{\frac{n}{2}}\left(\frac{1}{\sqrt2}\right).
\]
\item $n\in\{3,6,12,24\}$, $\rho^2=2n$, and $M$ is a minimal Cartan hypersurface, with principal curvatures
$\sqrt3,0,-\sqrt3$, each of multiplicity $\frac{n}{3}$.
\end{enumerate}
Conversely, these hypersurfaces satisfy the stated conditions.
\end{theorem}

\begin{samepage}
We next relax the mean curvature bound from order $n^{-1}$
to order $n^{-\frac12}$.

\begin{theorem}\label{thm:torus-rigidity}
Let $n\geq2$ and let $M^n$ be a closed Willmore hypersurface with
constant mean curvature and constant scalar curvature in $\Sn^{n+1}$.
If
\begin{equation}\label{eq:torus-main-assumptions}
 |H|\leq\frac{1}{3\sqrt n},\qquad n\leq\rho^2\leq2n,
\end{equation}
then exactly one of the following holds.
\begin{enumerate}
\item $\rho^2=n$ and $M$ is one of the Willmore tori $W_{m,n-m}$
in \eqref{eq:willmore-products}.
\item $\rho^2=2n$, $H=0$, and $M$ is a minimal Cartan hypersurface
with principal curvatures $\sqrt3,0,-\sqrt3$, each of multiplicity
$\frac n3$. In this case $n\in\{3,6,12,24\}$.
\end{enumerate}
\end{theorem}
\end{samepage}

Theorem~\ref{thm:torus-rigidity} extends the pinching interval of
Li and Zhang~\cite{LZ24} from $[n,\frac{5n}{3}]$ to $[n,2n]$
while retaining a mean curvature bound of order $n^{-\frac12}$.
The minimal Cartan hypersurfaces attain $2n$, so the gap is sharp.
At $\rho^2=n$, Theorem~\ref{thm:main} forces the Willmore torus to be
balanced and hence minimal, whereas Theorem~\ref{thm:torus-rigidity}
allows nonminimal tori in sufficiently large dimensions.
Section~\ref{sec:sqrt-product-rigidity} determines which products
in \eqref{eq:willmore-products} satisfy each bound.

We combine Li and Zhang's estimates~\cite{LZ24} for $\nabla^2h$
with the integral identities of Ge, Tan, Yan, and Zhang~\cite{GTYZ26}
for polynomials in $h$.
Sections~\ref{sec:preliminaries} and~\ref{sec:integral-identities}
derive the CMC identities and settle the minimal case.
Under $|H|\leq\frac1{3\sqrt n}$, Section~\ref{sec:upper-estimates}
excludes $n<\rho^2\leq\frac53n$ for $n\geq4$ and settles dimension four.
For $n\geq5$, Section~\ref{sec:ambient} treats the remaining interval
$\frac53n\leq\rho^2\leq2n$. Assuming $H\ne0$, we extend $\nabla h$ at each point of $M$ to a symmetric trilinear form on $\mathbb R^{n+2}$. The vanishing of four cubic integrals implies that each component of this extension has mean zero on $M$. A weighted Bochner identity gives
$\lambda_1(M)>\frac45$, where $\lambda_1(M)$ is the first positive
eigenvalue of $-\Delta$ on $M$. The Poincar\'e inequality applied
componentwise then contradicts the upper bound for the Dirichlet
integral obtained from Lemma~\ref{lem:square}.
Section~\ref{sec:sqrt-product-rigidity} completes both proofs and
establishes the optimal order of the mean curvature bound for minimality.
Section~\ref{sec:counterexample} gives the counterexample to
Conjecture~\ref{L-Z}.

\section{Preliminaries}
\label{sec:preliminaries}
Unless otherwise stated, $M^n$ is a closed Willmore hypersurface in
$\Sn^{n+1}$ with constant mean curvature and constant scalar curvature.
Classification is understood up to ambient congruence and finite coverings.
We work on a connected component, still denoted by $M$, and
interpret each classification componentwise. If $H\ne0$, the mean
curvature vector supplies a global unit normal. In the one-sided
minimal case we pass to the normal double cover.
All integrals over $M$ are taken with respect to the induced volume
measure, which is omitted from the notation. We write $\Vol(M)$ for the
volume of $M$.
Indices $i,j,k,l,\ldots$ range from $1$ to $n$.
At a fixed point, choose an orthonormal
frame with $h_{ij}=\lambda_i\delta_{ij}$ and write
$\bar\lambda_i=\lambda_i-H$ and $\bar h_{ij}=\bar\lambda_i\delta_{ij}$. Set
\[
 \begin{gathered}
 \bar f_j=\tr\bar h^j=\sum_i\bar\lambda_i^j,\qquad
 \bar h_{ijk}=\nabla_k\bar h_{ij}=h_{ijk},\\
 \bar h_{ijkl}=\nabla_l\nabla_k\bar h_{ij}=h_{ijkl},
 \end{gathered}
\]
and
\begin{align*}
 \bar A&=\sum_{i,j,k}\bar\lambda_i^2\bar h_{ijk}^2,&
 \bar B&=\sum_{i,j,k}\bar\lambda_i\bar\lambda_j\bar h_{ijk}^2,&
 \bar C&=\sum_{i,j,k}\bar\lambda_i\bar h_{ijk}^2.
\end{align*}
We use the curvature convention of Li and Zhang~\cite{LZ24}.
We denote the components of the curvature tensor of $M$ by $R_{ijkl}$. The Gauss, Codazzi, and Ricci equations take the form
\begin{align}
 R_{ijkl}&=\delta_{ik}\delta_{jl}-\delta_{il}\delta_{jk}
            +h_{ik}h_{jl}-h_{il}h_{jk},\label{eq:gauss-prelim}\\
 \bar h_{ijk}&=\bar h_{ikj},\label{eq:codazzi-prelim}\\
 \bar h_{ijkl}-\bar h_{ijlk}
 &=\sum_p\bigl(\bar h_{pj}R_{pikl}
                      +\bar h_{ip}R_{pjkl}\bigr).\label{eq:ricci-prelim}
\end{align}
In particular, $\bar h_{ijk}$ is fully symmetric, and in a principal frame
\begin{equation}\label{eq:commuted-diagonal}
 \bar h_{iikk}-\bar h_{kkii}
 =(\bar\lambda_i-\bar\lambda_k)
   \bigl[1+(\bar\lambda_i+H)(\bar\lambda_k+H)\bigr].
\end{equation}

For $\rho^2>0$, define
\begin{equation}\label{eq:parameters}
 t:=\frac{\rho^2-n}{\rho^2}.
\end{equation}
By Li~\cite[Theorem~1]{Li01}, the Willmore equation takes the form
\begin{equation}\label{eq:willmore-equation}
 \begin{aligned}
 0=&-\rho^{n-2}\left(2HS-nH^3-\sum_{i,j,k}h_{ij}h_{jk}h_{ki}\right)\\
 &+(n-1)\Delta(\rho^{n-2}H)
   -\sum_{i,j}(\rho^{n-2})_{ij}(nH\delta_{ij}-h_{ij}),
 \end{aligned}
\end{equation}
where $(\cdot)_{ij}$ is the covariant derivative relative to the induced metric and $\Delta$ is the Laplacian. Since $H$ and $\rho^2>0$ are constant, the
derivative terms vanish. Dividing by $\rho^{n-2}$ gives
\begin{equation}\label{eq:willmore-reduced}
 \tr h^3=2HS-nH^3.
\end{equation}
A direct computation gives Simons' identity in the form
\begin{equation}\label{eq:simons-shifted}
 \Delta\bar h_{ij}
 =(n-\rho^2+nH^2)\bar h_{ij}
     +nH\sum_k\bar h_{ik}\bar h_{kj}-H\rho^2\delta_{ij}.
\end{equation}
Taking its inner product with $\bar h$ yields
\begin{equation}\label{eq:simons-scalar}
 0=\frac12\Delta\rho^2
   =\sum_{i,j,k}\bar h_{ijk}^2
     +(n-\rho^2+nH^2)\rho^2+nH\bar f_3.
\end{equation}
Expanding \eqref{eq:willmore-reduced} in $\bar h$ and using
\eqref{eq:simons-scalar}, we obtain
\begin{equation}\label{eq:basic1}
 \bar f_1=0,\qquad \bar f_2=\rho^2,\qquad
 \bar f_3=-H\rho^2,\qquad
 \sum_{i,j,k}\bar h_{ijk}^2=t\rho^4.
\end{equation}

Differentiating the first three constant traces gives, for every $k$,
\begin{equation}\label{eq:constant-traces-first}
 \sum_i\bar h_{iik}
 =\sum_i\bar\lambda_i\bar h_{iik}
 =\sum_i\bar\lambda_i^2\bar h_{iik}=0.
\end{equation}
Their second derivatives also give, for every $k,l$,
\begin{align}
 \sum_{i,j}\bar h_{ij}\bar h_{ijkl}
 &=-\sum_{i,j}\bar h_{ijk}\bar h_{ijl},\label{eq:constant-quadratic-hessian}\\
 \sum_i\bar\lambda_i^2\bar h_{iikl}
 &=-2\sum_{i,j}\bar\lambda_i\bar h_{ijk}\bar h_{ijl}.
       \label{eq:constant-cubic-hessian}
\end{align}
Moreover, the last quantity in \eqref{eq:basic1} is constant, so
\begin{equation}\label{eq:constant-gradient-norm}
 \sum_{i,j,k}\bar h_{ijk}\bar h_{ijkl}=0
 \qquad\text{for every }l.
\end{equation}

Using
\eqref{eq:simons-shifted}, we have
\begin{equation}\label{eq:cubic-trace-laplacian}
 0=\frac13\Delta\bar f_3
   =2\bar C+nH\bigl(\bar f_4-H^2\rho^2-\rho^2\bigr).
\end{equation}
Set $l=k$ in
\eqref{eq:constant-cubic-hessian}, multiply by $\bar\lambda_k$,
and sum over $k$. We commute derivatives using
\eqref{eq:commuted-diagonal} and then apply
\eqref{eq:constant-quadratic-hessian}, \eqref{eq:cubic-trace-laplacian} and $\bar f_3=-H\rho^2$ to obtain
\begin{align}
 \bar A-2\bar B&=\rho^2(\bar f_4-H^2\rho^2-\rho^2),\notag\\
 2\bar C&=-(1-t)H(\bar A-2\bar B).\label{eq:basic2}
\end{align}
The full symmetry of $\bar h_{ijk}$ also gives
\begin{equation}\label{eq:X}
 \bar A+2\bar B
 =\frac13\sum_{i,j,k}
    (\bar\lambda_i+\bar\lambda_j+\bar\lambda_k)^2\bar h_{ijk}^2
 \geq0.
\end{equation}
Finally, differentiating $\bar f_4$ twice and using
\eqref{eq:simons-shifted}, we obtain
\begin{equation}\label{eq:lap4}
 \begin{aligned}
 \frac14\Delta\bar f_4
 &=(n-\rho^2+nH^2)\bar f_4+nH\bar f_5
       -H\rho^2\bar f_3+2\bar A+\bar B\\
 &=-t\rho^2\bar f_4+2\bar A+\bar B
       +nH\bar f_5+nH^2\bar f_4+H^2\rho^4.
 \end{aligned}
\end{equation}

Following Li and Zhang~\cite{LZ24}, let $a=(a_{ij})$ and
$\bar f$ be given by
\begin{equation}\label{eq:original-a-f}
 \begin{aligned}
 a_{ij}&=\sum_k\bar h_{ik}\bar h_{kj}+H\bar h_{ij}
                   -\frac{\rho^2}{n}\delta_{ij},\\
 \bar f&=\sum_{i,j}a_{ij}^2=\bar f_4-H^2\rho^2-\frac{\rho^4}{n}.
 \end{aligned}
\end{equation}
Thus $\sum\limits_i a_{ii}=\sum\limits_{i,j}a_{ij}\bar h_{ij}=0$, and
orthogonality gives
\begin{equation}\label{eq:scalar-f}
 \begin{aligned}
 \bar f+H^2\rho^2=\bar f_4-\frac{\rho^4}{n}=\sum_{i,j}(a_{ij}-H\bar h_{ij})^2.
 \end{aligned}
\end{equation}

We symmetrize the second covariant derivative of $\bar h$ by setting
\begin{equation}\label{eq:u}
 u_{ijkl}=\frac14(\bar h_{ijkl}+\bar h_{lijk}+\bar h_{klij}+\bar h_{jkli}).
\end{equation}
The Codazzi and Ricci identities imply that $u$ is fully symmetric.
Commuting derivatives gives
\begin{equation}\label{eq:gradient-bochner}
 \begin{aligned}
 \frac12\Delta\!\left(\sum_{i,j,k}\bar h_{ijk}^2\right)
 &=\sum_{i,j,k,l}\bar h_{ijkl}^2+6\bar B-3\bar A
       +3(n+2)H\bar C\\
 &\quad+\bigl[2n+3-\rho^2+(2n+3)H^2\bigr]
             \sum_{i,j,k}\bar h_{ijk}^2.
 \end{aligned}
\end{equation}
A direct expansion of the symmetrization, followed by the Ricci identity,
yields
\begin{equation}\label{eq:symmetrized-second-derivative}
 \begin{aligned}
 \sum_{i,j,k,l}\bar h_{ijkl}^2
 =\sum_{i,j,k,l}u_{ijkl}^2+\frac32\bigl(\bar A-2\bar B-2H\bar C
                           -t\rho^4-tH^2\rho^4\bigr).
 \end{aligned}
\end{equation}
Equivalent forms of these identities can also be found in \cite{LZ24}.
Since \eqref{eq:basic1} makes the left-hand side of
\eqref{eq:gradient-bochner} zero, substitution gives
\begin{equation}\label{eq:Uoriginal}
 \begin{aligned}
 t(2t-1)\rho^6
 =\sum_{i,j,k,l}u_{ijkl}^2-\frac32(\bar A-2\bar B)+\frac32t\rho^4+3(n+1)H\bar C+\left(\frac32+2n\right)tH^2\rho^4.
 \end{aligned}
\end{equation}
Substituting ${(\bar A-2\bar B)}=\rho^2\bar f+\frac{t\rho^6}{n}$ into \eqref{eq:Uoriginal}, we obtain
\begin{equation}\label{eq:Uexact}
 \begin{aligned}
 \sum_{i,j,k,l}u_{ijkl}^2
 &=t(2t-1)\rho^6+\frac{3}{2}\rho^2(\bar f+H^2\rho^2)+\frac{3t^2\rho^6}{2n}-3(n+1)H\bar C
   -\left[\frac{3}{2}+\left(\frac{3}{2}+2n\right)t\right]H^2\rho^4.
 \end{aligned}
\end{equation}

We shall compare \eqref{eq:Uexact} with the lower bound in
Lemma~\ref{lem:square}. The contractions used in its proof follow from
\eqref{eq:simons-shifted} and
\eqref{eq:constant-quadratic-hessian}--\eqref{eq:constant-gradient-norm}.
\begin{align}
 \sum_k u_{ijkk}
   &=-\frac{t\rho^2}{2}\bar h_{ij}+\frac{nH}{2}a_{ij},\label{eq:utrace}\\
   \sum_{i,j,k,l}u_{ijkl}\bar h_{ij}\delta_{kl}&=-\frac{t\rho^4}{2},\label{eq:uhd}\\
 \sum_{i,j,k,l}u_{ijkl}\bar h_{ij}\bar h_{kl}&=-\bar C,\label{eq:uphi}\\
 \sum_{i,j,k,l}u_{ijkl}a_{ij}\bar h_{kl}
 &=-\bar B-\frac{\bar A}{2}+\frac{t\rho^6}{2n}-H\bar C.\label{eq:ua}
\end{align}
These identities can also be found in \cite{LZ24}.

\begin{lemma}\label{lem:lower-equality}
Let $n\geq2$ and let $M^n$ be a closed Willmore hypersurface in
$\Sn^{n+1}$ with constant mean curvature and constant scalar curvature.
If $\rho^2=n$, then $M$ is a
Willmore torus $W_{m,n-m}$ in \eqref{eq:willmore-products}, with
\begin{equation}\label{eq:product-mean-curvature}
 |H|=\frac{|2m-n|}{\sqrt{m(n-m)}}.
\end{equation}
The same conclusion holds if $h$ has exactly two distinct constant
eigenvalues, without assuming $\rho^2=n$.
\end{lemma}

\begin{proof}
At $\rho^2=n$, Li~\cite[Theorem~3 and (1.5)]{Li01} identifies $M$ as
one of the products in \eqref{eq:willmore-products}. For a suitable
unit normal, its principal curvatures are $\sqrt{\frac{m}{n-m}}$
and $-\sqrt{\frac{n-m}{m}}$, with multiplicities
$m$ and $n-m$. Hence $H=\frac{2m-n}{\sqrt{m(n-m)}}$.

If $h$ has exactly two distinct constant eigenvalues, then
$\bar h_{ijk}=0$ whenever $i,j$ belong to the same eigenspace.
Every triple contains two indices from one eigenspace, so Codazzi
symmetry gives $\nabla\bar h=0$. Since $\rho^2>0$,
\eqref{eq:basic1} then yields $\rho^2=n$, reducing to the first case.
\end{proof}

\begin{lemma}\label{lem:lowdim}
Let $n\in\{2,3\}$ and let $M^n$ be a closed Willmore hypersurface in
$\Sn^{n+1}$ with constant mean curvature and constant scalar curvature.
If $n\leq\rho^2\leq2n$, then $M$ is congruent to
$W_{m,n-m}$ at $\rho^2=n$, or, when $n=3$, to the minimal Cartan
hypersurface at $\rho^2=6$. In particular, if $|H|\leq\frac2n$,
the first alternative is the balanced Clifford hypersurface.
\end{lemma}

\begin{proof}
The first three power sums of $h$ are constant. Newton's identities
therefore make its characteristic polynomial constant when $n=2,3$.
Thus the principal curvatures of $M$ and their multiplicities are constant, so $M$ is
isoparametric. There is more than one curvature because $\rho^2>0$.
Lemma~\ref{lem:lower-equality} treats the two-curvature case.
Three curvatures can occur only for $n=3$. Cartan's classification
\cite{Cartan39} gives multiplicity one and the principal curvatures
$\cot(\theta+\frac{j\pi}{3})$, $j=0,1,2$. Hence
$H=\cot(3\theta)$ and $\rho^2=6(1+H^2)\leq6$, which forces $H=0$
and identifies the minimal Cartan hypersurface.
Under the additional bound $|H|\leq\frac2n$, an unbalanced product
is excluded by \eqref{eq:product-mean-curvature}, since it has
$|H|>\frac2n$.
\end{proof}

The following equality criterion does not require the Willmore assumption.

\begin{lemma}\label{lem:cartan-equality}
Let $n\geq2$ and let $M^n$ be a closed hypersurface in $\Sn^{n+1}$.
If $H=0$, $\rho^2=2n$, and $h^3=3h$, then $M$ is a minimal Cartan hypersurface. In particular, $n\in\{3,6,12,24\}$.
\end{lemma}
\begin{proof}
The identity $h^3=3h$ places every eigenvalue in $\{\sqrt3,0,-\sqrt3\}$;
$\tr h=0$ and $|h|^2=2n$ force each multiplicity to be $\frac n3$.
Thus $M$ is isoparametric. By Cartan's classification~\cite[pp.~359--367]{Cartan39},
$\frac n3\in\{1,2,4,8\}$ and each local image is an open subset of
a minimal Cartan hypersurface. Fix a Cartan cubic vanishing on one
such patch. Its restriction to each connected Cartan patch is real
analytic, so it vanishes on the entire image by continuation across
overlapping patches. The immersion into the corresponding connected
zero level in $\Sn^{n+1}$ is a local diffeomorphism. Its image is open
and, by compactness, closed. Hence the immersion is a finite covering.
\end{proof}

\section{Integral identities and fourth-order inequalities}
\label{sec:integral-identities}

The algebraic identities in this section hold for a closed CMC
Willmore hypersurface with constant scalar curvature under
\begin{equation}\label{eq:upperrange}
 n\geq4,\qquad n\leq\rho^2\leq2n.
\end{equation}
Thus $0\leq t\leq\frac12$ and $3-4t>0$. Put
\begin{equation}\label{eq:defect}
 \psi=\frac{t\rho^4}{n(3-4t)}-\bar f-H^2\rho^2,
\end{equation}
where $\bar f$ is defined in \eqref{eq:original-a-f}. Hence, $\psi\leq \frac{t\rho^4}{n(3-4t)}\leq2n$. We write $x_+=\max\{x,0\}$ for the positive part of a real number.
No sign is assumed for $\psi$. Its definition makes \eqref{eq:deltapsi}
suitable for the maximum principle when $H=0$ and for the negative-part
estimate in Lemma~\ref{lem:improved-negative-part} otherwise.

Define
\begin{equation}\label{eq:cubics}
 r_{ij}=\sum_{k,l}\bar h_{ik}\bar h_{kl}\bar h_{lj}
       -\frac{3}{3-4t}\bar h_{ij}
       +\frac{H{\rho^2}}{n}\delta_{ij}.
\end{equation}
The coefficients in this polynomial expression are constant.
Equations~\eqref{eq:scalar-f} and \eqref{eq:defect}, together with
$(1-t)\rho^2=n$, give
$\frac{\bar f_4+\psi}{\rho^2}=\frac{3}{3-4t}$. Consequently,
\begin{equation}\label{eq:QJ}
 r_{ij}+\frac{\psi}{\rho^2}\bar h_{ij}=\sum_{k,l}\bar h_{ik}\bar h_{kl}\bar h_{lj}
       -\frac{\bar f_4}{\rho^2}\bar h_{ij}
       +\frac{H{\rho^2}}{n}\delta_{ij}.
\end{equation}
Since $\bar f_3=-H\rho^2$ and $\bar f_2=\rho^2$, these components satisfy
\begin{equation}\label{eq:QJ rel}
 \sum_i\left(r_{ii}+\frac{\psi}{\rho^2}\bar h_{ii}\right)=0,\qquad
 \sum_{i,j}\left(r_{ij}+\frac{\psi}{\rho^2}\bar h_{ij}\right)\bar h_{ij}=0.
\end{equation}
By the definition of $a_{ij}$ in \eqref{eq:original-a-f}, direct expansion gives
\begin{equation}\label{eq:Jidentity}
 \sum_{i,j}a_{ij}r_{ij}=\bar f_5+H\bar f_4+\frac{H\rho^4}{n}.
\end{equation}

\enlargethispage{\baselineskip}
\begin{lemma}\label{lem:defect}
Let $n\geq4$ and let $M^n$ be a closed Willmore hypersurface in
$\Sn^{n+1}$ with constant mean curvature and constant scalar curvature.
Suppose $n\leq\rho^2\leq2n$.
With $\bar f$, $\psi$, and $r_{ij}$ defined by \eqref{eq:original-a-f},
\eqref{eq:defect}, and \eqref{eq:cubics}, respectively, the following
identities hold:
\begin{align}
 \Delta\bar f&=(3-4t)\rho^2\bar f-\frac{t\rho^6}{n}
       +5(\bar A+2\bar B)+4nH\bar f_5+4nH^2\bar f_4+4nH^2\rho^2,\label{eq:deltaf}\\
 \Delta\psi&=(3-4t)\rho^2\psi-5(\bar A+2\bar B)
       -4nH\bar f_5-4nH^2\bar f_4-H^2\rho^4,\label{eq:deltapsi}\\
 \int_M(\bar A+2\bar B)
 &=\frac{(3-4t)\rho^2}{5}\int_M\psi-\frac15\int_M(4nH\bar f_5+4nH^2\bar f_4+H^2\rho^4).\label{eq:intX}
\end{align}
Moreover,
\begin{equation}\label{eq:forcingbound}
 \left|\bar f_5+H\bar f_4+\frac{H\rho^4}{n}\right|
 \leq\sqrt{\bar f}\sqrt{\sum_{i,j}\left(r_{ij}+\frac{\psi}{\rho^2}\bar h_{ij}\right)^2}.
\end{equation}
\end{lemma}
\begin{proof}
Using
$4(2\bar A+\bar B)=5{(\bar A+2\bar B)}+3{(\bar A-2\bar B)}$ in \eqref{eq:lap4} and substituting
${(\bar A-2\bar B)}=\rho^2\bar f+\frac{t\rho^6}{n}$ yields \eqref{eq:deltaf}. The other identities follow from $(3-4t)\rho^2(\bar f+H^2\rho^2+\psi)=\frac{t\rho^6}{n}$ and integration.
Since $\sum\limits_{i,j}a_{ij}\bar h_{ij}=0$, Cauchy's inequality
applied to \eqref{eq:Jidentity} gives \eqref{eq:forcingbound}.
\end{proof}

By \eqref{eq:basic1}--\eqref{eq:basic2},
$2\bar C=-H(n\bar f+\sum\limits_{i,j,k}\bar h_{ijk}^2)$. Hence
\begin{equation}\label{eq:shifted-gradient-square}
\begin{aligned}
 \frac13\sum_{i,j,k}
       (\bar\lambda_i+\bar\lambda_j+\bar\lambda_k+3H)^2\bar h_{ijk}^2
 &=\bar A+2\bar B-3nH^2\bar f\geq0.
\end{aligned}
\end{equation}

For a smooth symmetric two-tensor $T$ on a closed Riemannian manifold,
Ge, Tan, Yan, and Zhang~\cite[Lemma~2.2]{GTYZ26} give the identity
\begin{equation}\label{eq:weitzenbock}
 \begin{aligned}
 \int_M\sum_{i,j,k}T_{ijk}T_{ikj}
 &=\int_M\sum_i\Big(\sum_jT_{ijj}\Big)^2-\int_M\sum_{i<j}K_{ij}(T_{ii}-T_{jj})^2.
 \end{aligned}
\end{equation}
Here $K_{ij}$ is the sectional curvature of the plane spanned by
the $i$th and $j$th frame vectors, and the curvature term is
evaluated in a frame diagonalizing $T$.

The cyclic average of the derivative terms in \eqref{eq:weitzenbock}
leads to the following sum of squares.
\begin{proposition}\label{prop:integral}
Let $n\geq4$ and let $M^n$ be a closed Willmore hypersurface in
$\Sn^{n+1}$ with constant mean curvature and constant scalar curvature.
Suppose $n\leq\rho^2\leq2n$. For $c\in\mathbb R$, set
\[
 Z(c)=\sum_{i,j,k}\left[
 \frac14\left(\bar\lambda_i^2+\bar\lambda_j^2+\bar\lambda_k^2-6c\right)^2
 +\frac1{12}\left(\bar\lambda_i+\bar\lambda_j+\bar\lambda_k\right)^4
 \right]\bar h_{ijk}^2 .
\]
Then
\begin{equation}\label{eq:exactintegral}
 \begin{aligned}
 &n\int_M\sum_{i,j}\left(r_{ij}+\frac{\psi}{\rho^2}\bar h_{ij}\right)^2
    +\int_M Z\!\left(\frac1{3-4t}\right)\\
 =&t\int_M\psi^2
   +\frac{3}{3-4t}\int_M(\bar A+2\bar B)-nH\int_M\sum_{i,j,k}h_{ij}r_{jk}r_{ki}.
 \end{aligned}
\end{equation}
Using \eqref{eq:intX}, we may rewrite \eqref{eq:exactintegral} as
\begin{align}\label{eq:cubic-integral-reduction}
 &\int_M\sum_{i,j}\left(r_{ij}+\frac{\psi}{\rho^2}\bar h_{ij}\right)^2
    +\frac1n\int_M Z\!\left(\frac1{3-4t}\right)-\frac tn\int_M\psi^2
    -\frac{3\rho^2}{5n}\int_M\psi\notag\\
 &+\frac{12H}{5(3-4t)}\int_M
       \left(\bar f_5+H\bar f_4+\frac{H\rho^4}{n}\right)
       -\frac{9H^2\rho^4}{5n(3-4t)}\Vol(M)\notag\\
 =&-H\int_M\sum_{i,j,k}h_{ij}r_{jk}r_{ki}.
\end{align}
If $-Hh_{ii}\leq\varepsilon$ in every principal direction on $M$
for some constant $\varepsilon$, then
\begin{equation}\label{eq:localized-signed-integral}
		-H\int_M\sum_{i,j,k}h_{ij}r_{jk}r_{ki}\leq\varepsilon\int_M\sum_{i,j}
		\left(r_{ij}+\frac{\psi}{\rho^2}\bar h_{ij}\right)^2
		+\frac{\varepsilon}{\rho^2}\int_M\psi^2 .
\end{equation}
One may take $\varepsilon=|H|\max_{M,i}|\bar\lambda_i|-H^2$.
\end{proposition}
\begin{proof}
By \eqref{eq:basic1} and \eqref{eq:cubics}, $\sum\limits_ir_{ii}=0$.
Orthogonality in \eqref{eq:QJ rel} gives
\begin{align}
 &\sum_{i,j}r_{ij}\bar h_{ij}=-\psi,\qquad
 \sum_{i,j}r_{ij}^2=\sum_{i,j}\left(r_{ij}+\frac{\psi}{\rho^2}\bar h_{ij}\right)^2+\frac{\psi^2}{\rho^2},\label{eq:Rnorm}\\
 &\sum_{i,j}\left(
       \sum_{k,l}\bar h_{ik}\bar h_{kl}\bar h_{lj}
       -\frac{\rho^2}{n}\bar h_{ij}\right)^2=\sum_{i,j}\left(r_{ij}+\frac{\psi}{\rho^2}\bar h_{ij}\right)^2+\frac{(\bar f+H^2\rho^2)^2}{\rho^2}
       +\frac{H^2\rho^4}{n}.\label{eq:Zsplit}
\end{align}
Identity~\eqref{eq:Zsplit} uses the orthogonal decomposition
\[
 \sum_{k,l}\bar h_{ik}\bar h_{kl}\bar h_{lj}
       -\frac{\rho^2}{n}\bar h_{ij}
 =\left(r_{ij}+\frac{\psi}{\rho^2}\bar h_{ij}\right)+\left(\frac{\bar f}{\rho^2}+H^2\right)\bar h_{ij}
       -\frac{H\rho^2}{n}\delta_{ij}.
\]
We differentiate \eqref{eq:cubics} covariantly before diagonalizing $\bar h$.
In a local orthonormal frame that is geodesic and principal at the
point of evaluation, the product rule gives
\begin{equation}\label{eq:Rderivative}
\begin{aligned}
 r_{ijk}
 &=\bigl[\bar h^2(\nabla_k\bar h)+\bar h(\nabla_k\bar h)\bar h
          +(\nabla_k\bar h)\bar h^2\bigr]_{ij}
          -\frac{3}{3-4t}\bar h_{ijk}\\
 &=\left(\bar\lambda_i^2+\bar\lambda_i\bar\lambda_j+\bar\lambda_j^2
          -\frac{3}{3-4t}\right)\bar h_{ijk}.
\end{aligned}
\end{equation}
No eigenvalue is differentiated, so \eqref{eq:Rderivative} also holds
at repeated eigenvalues. Setting $k=j$ and summing over $j$ gives
$\sum\limits_jr_{ijj}=0$ by \eqref{eq:constant-traces-first} and the
symmetry of $\bar h_{ijk}$.

In a common principal frame for $r$ and $\bar h$, the Gauss equation gives the sectional
curvature $K_{ij}=1+(\bar\lambda_i+H)(\bar\lambda_j+H)$.
The trace identities $\sum\limits_i\bar\lambda_i=\sum\limits_ir_{ii}=0$,
together with \eqref{eq:Rnorm} and $h_{ij}=\bar h_{ij}+H\delta_{ij}$,
give the curvature term in \eqref{eq:weitzenbock}:
\begin{equation}\label{eq:curvature}
 \sum_{i<j}K_{ij}(r_{ii}-r_{jj})^2
 =n\sum_{i,j}\left(r_{ij}+\frac{\psi}{\rho^2}\bar h_{ij}\right)^2-t\psi^2+nH\sum_{i,j,k}h_{ij}r_{jk}r_{ki}.
\end{equation}

For $c\in\mathbb R$, set $\mathcal P(x,y)=x^2+xy+y^2-3c$.
Direct expansion gives, for all $x,y,z\in\mathbb R$,
\begin{equation}\label{eq:cyclicpoly}
 \begin{split}
 &\frac{\mathcal P(x,y)\mathcal P(x,z)+\mathcal P(y,z)\mathcal P(y,x)+\mathcal P(z,x)\mathcal P(z,y)}3\\
 =&\frac14(x^2+y^2+z^2-6c)^2
       +\frac1{12}(x+y+z)^4-c(x+y+z)^2.
 \end{split}
\end{equation}
By the symmetry of $\bar h_{ijk}$, we may average $r_{ijk}r_{ikj}$
over cyclic permutations of $i,j,k$. Applying \eqref{eq:cyclicpoly}
with $c=\frac1{3-4t}$ to the factors in \eqref{eq:Rderivative} gives
\[
 \sum_{i,j,k}r_{ijk}r_{ikj}
 =Z\!\left(\frac1{3-4t}\right)-\frac{3(\bar A+2\bar B)}{3-4t}.
\]
Applying \eqref{eq:weitzenbock} to $r$ and using
\eqref{eq:curvature} proves \eqref{eq:exactintegral}.
Substituting \eqref{eq:intX} into \eqref{eq:exactintegral} and dividing
by $n$ gives \eqref{eq:cubic-integral-reduction}.
In a common principal frame for $h$ and $r$, the bound
$-Hh_{ii}\leq\varepsilon$ gives
\[
 -H\sum_{i,j,k}h_{ij}r_{jk}r_{ki}
 =\sum_i(-Hh_{ii})r_{ii}^2
 \leq\varepsilon\sum_{i,j}r_{ij}^2 .
\]
Integration and \eqref{eq:Rnorm} give \eqref{eq:localized-signed-integral}.
The stated choice of $\varepsilon$ follows from $h_{ii}=H+\bar\lambda_i$.
\end{proof}

Let $\sum\limits_{\mathrm{cyc}(j,k,l)}$ denote the sum over
$(j,k,l),(k,l,j),(l,j,k)$, with $i$ fixed. Define
\begin{equation}\label{eq:sym}
 \begin{aligned}
 q_{ij}&=\sum_{k,l}\bar h_{ik}\bar h_{kl}\bar h_{lj}
       -\rho^2\left(\frac1n-\frac t4\right)\bar h_{ij},\\
 \Pi_{ijkl}&=\sum_{\mathrm{cyc}(j,k,l)}
       \left(a_{ij}\bar h_{kl}+a_{kl}\bar h_{ij}
                    -2H\bar h_{ij}\bar h_{kl}\right).
 \end{aligned}
\end{equation}
For $H=0$, the components $q_{ij}$ and the square in the proof of
Lemma~\ref{lem:square} reduce to the expressions of Ge, Tan, Yan, and
Zhang~\cite[(2.20), (2.23)]{GTYZ26} for $\tr h^3=0$.

\begin{lemma}\label{lem:square}
Let $n\geq4$ and let $M^n$ be a closed Willmore hypersurface in
$\Sn^{n+1}$ with constant mean curvature and constant scalar curvature.
If $n\leq\rho^2\leq2n$, then for every $\beta\in\mathbb R$,
\begin{equation}\label{eq:squarefinal}
 \begin{aligned}
 \sum_{i,j,k,l}u_{ijkl}^2
 &\geq \rho^2\left(\frac{3(3-4t)}5+\frac{12t}{n+4}-\frac32\right)
          (\bar f+H^2\rho^2)-\frac35\Delta\bar f\\
 &\quad+\frac{12t\rho^6}{5n}+\frac{3t^2\rho^6}{2(n+4)}
       -\frac{6n}{n+4}\left[\sum_{i,j}\left(r_{ij}+\frac{\psi}{\rho^2}\bar h_{ij}\right)^2
                         +\frac{(\bar f+H^2\rho^2)^2}{\rho^2}\right]\\
 &\quad+\frac{4nH[3(n-1)-5\beta]}{5(n+4)}
       \left(\bar f_5+H\bar f_4+\frac{H\rho^4}{n}\right)\\
 &\quad+\frac{(2\beta+3)n^2}{2(n+4)}H^2\bar f
       +\left(\frac{\beta nt}{n+4}-\frac{33}{10}-\frac6{n+2}\right)H^2\rho^4\\
 &\quad+\frac{\beta(6-\beta)}3H^2
       \left[\frac{2n}{n+4}(\bar f+H^2\rho^2)+\frac{n+4}{n+2}\rho^4\right].
 \end{aligned}
\end{equation}
\end{lemma}
\begin{proof}
By \eqref{eq:sym} and the orthogonal decomposition following
\eqref{eq:Zsplit}, we have
\[
 \sum_{i,j}q_{ij}^2
 =\sum_{i,j}\left(r_{ij}+\frac{\psi}{\rho^2}\bar h_{ij}\right)^2
  +\frac1{\rho^2}\left(\bar f+H^2\rho^2+\frac{t\rho^4}{4}\right)^2
  +\frac{H^2\rho^4}{n}.
\]
Expanding the cyclic sums in \eqref{eq:sym} and using
\eqref{eq:original-a-f}, \eqref{eq:scalar-f}, and \eqref{eq:Zsplit} gives
\begin{gather}
 \begin{aligned}
 \sum_{i,j,k,l}\Pi_{ijkl}^2
   &=6\rho^2(\bar f+H^2\rho^2)
       +24\sum_{i,j}\left(r_{ij}+\frac{\psi}{\rho^2}\bar h_{ij}\right)^2\\
   &\quad+\frac{24(\bar f+H^2\rho^2)^2}{\rho^2}
       +\frac{6(n+4)}{n}H^2\rho^4,
 \end{aligned}\label{eq:Pnorm}\\
 \sum_{i,j,k,l}\Biggl[\,
     \sum_{\mathrm{cyc}(j,k,l)}(\delta_{ij}q_{kl}+\delta_{kl}q_{ij})
     \,\Biggr]^2=6(n+4)\sum_{i,j}q_{ij}^2+6\bar f_3^2,\label{eq:Gnorm}\\
 \sum_{i,j,k,l}\Pi_{ijkl}
     \Biggl[\,\sum_{\mathrm{cyc}(j,k,l)}
       (\delta_{ij}q_{kl}+\delta_{kl}q_{ij})\,\Biggr]=24\sum_{i,j}q_{ij}^2
            -6t\rho^2\sum_{i,j}\bar h_{ij}q_{ij}.\label{eq:PG}
\end{gather}
The full symmetry of $u$, together with \eqref{eq:utrace} and
\eqref{eq:uphi}--\eqref{eq:ua}, gives
\begin{gather}
 \sum_{i,j,k,l}u_{ijkl}\Pi_{ijkl}
   =-3(\bar A+2\bar B)+\frac{3t\rho^6}{n},\label{eq:uP}\\
 \sum_{i,j,k,l}u_{ijkl}
     \Biggl[\,\sum_{\mathrm{cyc}(j,k,l)}
       (\delta_{ij}q_{kl}+\delta_{kl}q_{ij})\,\Biggr]=-3t\rho^2\sum_{i,j}\bar h_{ij}q_{ij}
         +3nH\sum_{i,j}a_{ij}q_{ij}.\label{eq:uG}
\end{gather}

Let $w_{ijkl}$ be the components of the trace-free part of the
symmetric product of $\bar h$ with itself, given by
\begin{equation}\label{eq:trace-free-product}
\begin{aligned}
 w_{ijkl}
 &=\frac13\sum_{\mathrm{cyc}(j,k,l)}\bar h_{ij}\bar h_{kl}-\frac2{3(n+4)}\sum_{\mathrm{cyc}(j,k,l)}
       \left[\delta_{ij}(a_{kl}-H\bar h_{kl})
             +\delta_{kl}(a_{ij}-H\bar h_{ij})\right]\\
 &\quad-\frac{2\rho^2}{3n(n+2)}
       \sum_{\mathrm{cyc}(j,k,l)}\delta_{ij}\delta_{kl}.
\end{aligned}
\end{equation}
By \eqref{eq:original-a-f} and \eqref{eq:trace-free-product}, we have
\[
 \sum_k w_{ijkk}=0,\qquad
 \sum_{i,j,k,l}w_{ijkl}^2
 =\frac{2n}{3(n+4)}(\bar f+H^2\rho^2)
       +\frac{n+4}{3(n+2)}\rho^4.
\]
Using \eqref{eq:utrace}--\eqref{eq:ua}, \eqref{eq:sym},
\eqref{eq:trace-free-product} and $2\bar C=-H(n\bar f+t\rho^4)$, we obtain
\[
 2\sum_{i,j,k,l}\Bigl(u_{ijkl}-\frac12\Pi_{ijkl}\Bigr)w_{ijkl}
       -6H\sum_{i,j,k,l}w_{ijkl}^2
 =\frac n{n+4}\biggl[nH\bar f+tH\rho^4
       -4\Bigl(\bar f_5+H\bar f_4+\frac{H\rho^4}{n}\Bigr)\biggr].
\]
By \eqref{eq:utrace} and \eqref{eq:sym},
\[
 \sum_k\left(u_{ijkk}-\frac12\Pi_{ijkk}\right)
 =\frac{nH}2a_{ij}-2q_{ij},\qquad \sum_iq_{ii}=-H\rho^2 .
\]
Since $a$ and $w$ are trace-free, a direct calculation gives
\begin{equation}\label{eq:fourth-trace-norm}
\begin{aligned}
 0&\leq\sum_{i,j,k,l}\Biggl[u_{ijkl}-\frac12\Pi_{ijkl}
   +\frac2{n+4}\sum_{\mathrm{cyc}(j,k,l)}
       (\delta_{ij}q_{kl}+\delta_{kl}q_{ij})-\beta Hw_{ijkl}\\
 &\qquad-\frac{nH}{2(n+4)}\sum_{\mathrm{cyc}(j,k,l)}
       (\delta_{ij}a_{kl}+\delta_{kl}a_{ij})
   +\frac{2H\rho^2}{(n+2)(n+4)}
       \sum_{\mathrm{cyc}(j,k,l)}\delta_{ij}\delta_{kl}\Biggr]^2\\
 &=\sum_{i,j,k,l}\Biggl[u_{ijkl}-\frac12\Pi_{ijkl}
   +\frac2{n+4}\sum_{\mathrm{cyc}(j,k,l)}
       (\delta_{ij}q_{kl}+\delta_{kl}q_{ij})-\beta Hw_{ijkl}\Biggr]^2\\
 &\quad-\frac{3n^2}{2(n+4)}H^2\bar f
       -\frac{12n}{(n+2)(n+4)^2}H^2\rho^4 .
\end{aligned}
\end{equation}
Since $\sum\limits_{i,j}a_{ij}q_{ij}=\sum\limits_{i,j}a_{ij}r_{ij}$
and $w$ is orthogonal to the cyclic sum in \eqref{eq:Gnorm},
expanding \eqref{eq:fourth-trace-norm} using
\eqref{eq:Jidentity}, \eqref{eq:deltaf}, \eqref{eq:Pnorm}--\eqref{eq:uG}
and the above identities gives \eqref{eq:squarefinal}.
\end{proof}

For use in Lemma~\ref{lem:D3-initial}, we give an algebraic estimate
by the method of Li and Zhang~\cite{LZ24}.

\begin{lemma}\label{lem:algebraic-maximum}
Let $n\geq4$ and let $M^n$ be a closed Willmore hypersurface in
$\Sn^{n+1}$ with constant mean curvature and constant scalar curvature.
Suppose $n\leq\rho^2\leq2n$. For every $\epsilon>0$,
\begin{equation}\label{eq:baseline-algebra}
 \bar A-\bar B-\epsilon(\bar A-2\bar B)
 \leq\left(\frac t3+\frac{t^2}{9\epsilon}\right)\rho^6
                  +\left(\frac23-\epsilon\right)t\rho^4.
\end{equation}
\end{lemma}
\begin{proof}
Let $\bar\lambda_1$ and $\bar\lambda_2$ be the smallest and largest
traceless principal curvatures, respectively. Their product is nonpositive.
Full symmetry of $\bar h_{ijk}$ and \eqref{eq:basic1} give
\[
 \bar A-\bar B
 \leq\frac13(\bar\lambda_1-\bar\lambda_2)^2t\rho^4.
\]
Indeed, the sum of the three squared pairwise differences of any
three numbers in $[\bar\lambda_1,\bar\lambda_2]$ is at most
$2(\bar\lambda_1-\bar\lambda_2)^2$.
By \eqref{eq:basic1} and \eqref{eq:basic2},
\[
\begin{aligned}
 \bar A-2\bar B-t\rho^4
 &=\frac1{\rho^2}\sum_i
       (\rho^2\bar\lambda_i^2-\bar f_3\bar\lambda_i-\rho^2)^2\\
 &\geq\rho^2
    \frac{(\bar\lambda_1-\bar\lambda_2)^2}
         {\bar\lambda_1^2+\bar\lambda_2^2}
          (1+\bar\lambda_1\bar\lambda_2)^2\\
 &\geq\rho^2(1+\bar\lambda_1\bar\lambda_2)^2.
\end{aligned}
\]
The first inequality follows from Cauchy's inequality applied to the terms with $i=1,2$ with weights $\bar\lambda_2$ and $-\bar\lambda_1$, respectively.
Since
$(\bar\lambda_1-\bar\lambda_2)^2
 \leq\rho^2+2-2(1+\bar\lambda_1\bar\lambda_2)$,
we obtain
\begin{align*}
 \bar A-\bar B-\epsilon(\bar A-2\bar B)
 &\leq\left(\frac t3+\frac{t^2}{9\epsilon}\right)\rho^6
       +\left(\frac23-\epsilon\right)t\rho^4
       -\epsilon\rho^2\left(1+\bar\lambda_1\bar\lambda_2
                          +\frac{t\rho^2}{3\epsilon}\right)^2\\
 &\leq\left(\frac t3+\frac{t^2}{9\epsilon}\right)\rho^6
       +\left(\frac23-\epsilon\right)t\rho^4 .\qedhere
\end{align*}
\end{proof}

For $n\geq5$, the minimal case is a consequence of
Lemma~\ref{lem:lower-equality} and \cite[Theorem~1.1]{GTYZ26}.
We give a direct proof for all $n\geq4$ using
\eqref{eq:cubic-integral-reduction} and \eqref{eq:squarefinal}.

\begin{lemma}\label{lem:minimal-upper-equality}
Let $n\geq4$ and let $M^n$ be a closed minimal Willmore hypersurface
in $\Sn^{n+1}$ with constant scalar curvature. If
$n\leq\rho^2\leq2n$, then either $\rho^2=n$ and $M$ is a balanced
Willmore torus, or $\rho^2=2n$ and $M$ is a minimal Cartan
hypersurface, with $n\in\{6,12,24\}$ in the latter case.
\end{lemma}
\begin{proof}
Here $0\leq t\leq\frac12$ and $H=0$, so \eqref{eq:squarefinal} is independent of $\beta$.
Since $\bar A+2\bar B\geq0$, the maximum principle applied to
\eqref{eq:deltapsi}, together with \eqref{eq:defect}, gives
\[
 0\leq\psi\leq\frac{t\rho^4}{n(3-4t)},\qquad
 0\leq\bar f\leq\frac{t\rho^4}{n(3-4t)}.
\]
Substituting \eqref{eq:Uexact} into \eqref{eq:squarefinal} and using \[
\bar f^2\leq\frac{t\rho^4}{n(3-4t)}\bar f,
\qquad
\psi^2\leq\frac{t\rho^4}{n(3-4t)}\psi,
\]
we combine the integrated inequality with $\frac{6n}{n+4}$ times \eqref{eq:cubic-integral-reduction}. By \eqref{eq:defect}, we obtain
\begin{equation}\label{eq:minimal-interval-comparison}
\begin{aligned}
 &\frac{t\rho^6(1-2t)}n
 \left(n+\frac6{3-4t}
       -\frac{24t(1-2t)}{(n+4)(3-4t)^2}\right)\Vol(M)\\
 &+\rho^2\left(
       \frac{6n+6+12t(n-1)}{5(n+4)}
       +\frac{6t(1-2t)}{(n+4)(3-4t)(1-t)}\right)\int_M\psi\\
 &+\frac6{n+4}\int_M Z\!\left(\frac1{3-4t}\right)\leq0.
\end{aligned}
\end{equation}
The coefficient of $\int_M\psi$ is strictly positive.
Moreover, $(n+4)(3-4t)\geq4t(1-2t)$, so the first coefficient
is at least $t\rho^6(1-2t)$. All terms are therefore
nonnegative, and $t=0$ or $t=\frac12$, with $\psi=0$.
If $t=0$, Lemma~\ref{lem:lower-equality} gives a Willmore torus,
which is balanced because $H=0$.
If $t=\frac12$, then $\psi=H=0$, so \eqref{eq:intX} gives
$\int_M(\bar A+2\bar B)=0$. Nonnegativity in
\eqref{eq:exactintegral} forces $r_{ij}=0$; hence \eqref{eq:cubics}
becomes $h^3=3h$.
Lemma~\ref{lem:cartan-equality} gives the second alternative.
\end{proof}

\section{Pinching and rigidity estimates}
\label{sec:upper-estimates}

Under the geometric hypotheses of Section~\ref{sec:preliminaries},
we estimate the negative part of $\psi$ and use the resulting
inequality to exclude $n<\rho^2\leq\frac53n$ when
$|H|\leq\frac1{3\sqrt n}$.

\begin{lemma}\label{lem:improved-negative-part}
Let $n\geq4$ and let $M^n$ be a closed Willmore hypersurface in
$\Sn^{n+1}$ with constant mean curvature and constant scalar curvature.
Assume $n\leq\rho^2\leq2n$ and choose the normal so that $H\geq0$. Then
\begin{equation}\label{eq:negative-part-on-sublevel}
\begin{aligned}
 (3-4t)\rho^2\int_M(-\psi)_+
 &\leq\int_{\{\psi<0\}}\Biggl[3H^2\rho^4-5(\bar A+2\bar B)-4nH\left(\bar f_5+H\bar f_4+\frac{H\rho^4}{n}\right)\Biggr].
\end{aligned}
\end{equation}
\end{lemma}
\begin{proof}
For each regular value $b<0$ of $\psi$, the outward unit normal
to $\{\psi<b\}$ is $\frac{\nabla\psi}{|\nabla\psi|}$ on its boundary.
The divergence theorem therefore gives
\[
 \int_{\{\psi<b\}}\Delta\psi
 =\int_{\{\psi=b\}}|\nabla\psi|\geq0.
\]
As $b\uparrow0$ through regular values, dominated convergence gives
$\int_{\{\psi<0\}}\Delta\psi\geq0$.
Since $\int_{\{\psi<0\}}\psi=-\int_M(-\psi)_+$,
\eqref{eq:deltapsi} implies \eqref{eq:negative-part-on-sublevel}.
\end{proof}

\begin{lemma}\label{lem:D3-geometry}
Let $n\geq4$ and let $M^n$ be a closed Willmore hypersurface in
$\Sn^{n+1}$ with constant mean curvature and constant scalar curvature.
Suppose $|H|\leq\frac1{3\sqrt n}$ and $n<\rho^2\leq2n$.
Then, for every $i$,
\begin{equation}\label{eq:D3-orthogonal-radius}
 \left(\bar\lambda_i^2+H\bar\lambda_i-\frac{\rho^2}{n}\right)^2
 \leq\bar f\left(\frac{n-1}{n}-\frac{\bar\lambda_i^2}{\rho^2}\right).
\end{equation}
Moreover,
\begin{equation}\label{eq:D3-cubic-radius}
 \max_i\bar\lambda_i^2\leq\frac{\rho^2}{2}+\frac23|H|\rho.
\end{equation}
For every $v=(v_1,\ldots,v_n)\in\mathbb R^n$ satisfying $\sum\limits_i v_i=\sum\limits_i\bar\lambda_i v_i=0$, we have
\begin{equation}\label{eq:D3-two-orthogonal-contraction}
 \Big|\sum_i\bar\lambda_i v_i^2\Big|
 \leq\rho\sqrt{\frac{n-2}{2n}}\sum_i v_i^2.
\end{equation}
At a maximum of $\bar f$ the signed contraction satisfies
\begin{equation}\label{eq:D3-maximum-before-cap}
 \big[(3-4t)\rho^2+11nH^2\big]\bar f
       +4nH\sum_i\bar\lambda_i a_{ii}^2
 \leq t\rho^4\left(\frac{\rho^2}{n}+4H^2\right).
\end{equation}
\end{lemma}
\begin{proof}
In a principal frame, \eqref{eq:original-a-f} gives
$a_{ii}=\bar\lambda_i^2+H\bar\lambda_i-\frac{\rho^2}{n}$.
The trace identities then show that $(a_{ii})$ is orthogonal to both
$(1,\ldots,1)$ and $(\bar\lambda_i)$. Projecting the $i$th coordinate vector onto their
common orthogonal complement and applying Cauchy's inequality gives
\eqref{eq:D3-orthogonal-radius}.

For \eqref{eq:D3-cubic-radius}, it suffices to consider indices with $\bar\lambda_i^2>\frac{\rho^2}{2}$.
Since $\sqrt x+\sqrt{\rho^2-x}\geq\rho$ on $[0,\rho^2]$,
\[
\begin{aligned}
 \frac32\rho\left(\bar\lambda_i^2-\frac{\rho^2}{2}\right)
 &\leq\frac32\int_{\frac{\rho^2}{2}}^{\bar\lambda_i^2}
          \left(\sqrt x+\sqrt{\rho^2-x}\right)\,\dd x=|\bar\lambda_i|^3-(\rho^2-\bar\lambda_i^2)^{\frac32}
 \leq |H|\rho^2 .
\end{aligned}
\]
The last inequality follows from $\bar f_3=-H\rho^2$ and
$\sum\limits_{j\ne i}|\bar\lambda_j|^3\leq(\rho^2-\bar\lambda_i^2)^{\frac32}$.
Dividing by $\frac32\rho$ and taking the maximum over $i$ gives
\eqref{eq:D3-cubic-radius}.

By homogeneity, it suffices to prove \eqref{eq:D3-two-orthogonal-contraction}
when $\sum\limits_i v_i^2=1$. Projecting $(v_i^2)$ onto the common
orthogonal complement of $(1,\ldots,1)$ and $(v_i)$ gives
\[
 \Big|\sum_i\bar\lambda_i v_i^2\Big|^2
 \leq\rho^2\left[\sum_i v_i^4-\left(\sum_i v_i^3\right)^2-\frac1n\right].
\]
Completing the square at the midpoint of $[\min_i v_i,\max_i v_i]$, we obtain
\[
\begin{aligned}
 \sum_i v_i^4-\left(\sum_i v_i^3\right)^2
 &=\sum_i v_i^2\left(v_i-\frac{\max_j v_j+\min_j v_j}{2}\right)^2-\left(\sum_i v_i^3-\frac{\max_j v_j+\min_j v_j}{2}\right)^2\\
 &\leq\frac14\left(\max_i v_i-\min_i v_i\right)^2
 \leq\frac12\sum_i v_i^2=\frac12.
\end{aligned}
\]
This proves \eqref{eq:D3-two-orthogonal-contraction}.

By \eqref{eq:original-a-f}
\[
 \bar f_5+H\bar f_4+\frac{H\rho^4}{n}
 =\sum_i\bar\lambda_i a_{ii}^2-H\bar f .
\]
At a maximum of $\bar f$, combining this identity with \eqref{eq:deltaf}, \eqref{eq:shifted-gradient-square} and $\Delta\bar f\leq0$ yields
\eqref{eq:D3-maximum-before-cap}.
\end{proof}

Under \eqref{eq:upperrange}, the definition \eqref{eq:defect} gives
\begin{equation}\label{eq:D3-initial-moment-bounds}
\begin{aligned}
 \psi^2-\frac{t\rho^4}{n(3-4t)}\psi
 &=(\bar f+H^2\rho^2)^2-\frac{t\rho^4}{n(3-4t)}(\bar f+H^2\rho^2)\\
 &=-\psi(\bar f+H^2\rho^2)
 \leq(-\psi)_+(\bar f+H^2\rho^2).
\end{aligned}
\end{equation}
In \eqref{eq:squarefinal} with $\beta=0$, we subtract the squared norm
of the trace component computed in \eqref{eq:fourth-trace-norm} from the lower bound.
Substituting \eqref{eq:Uexact} on the left and using
\eqref{eq:D3-initial-moment-bounds} and $2\bar C=-H(n\bar f+t\rho^4)$
from \eqref{eq:basic2}, we obtain after integration
\begin{equation}\label{eq:D3-common-fourth-order}
\begin{aligned}
 &\frac{t(1-2t)n^2}{(1-t)^3}
  \left(n+\frac6{3-4t}-\frac{24t(1-2t)}{(n+4)(3-4t)^2}\right)\Vol(M)\\
 &+\frac{12n(n-1)H}{5(n+4)}
     \int_M\left(\bar f_5+H\bar f_4+\frac{H\rho^4}{n}\right)
     -\frac{6n}{n+4}\int_M\sum_{i,j}
          \left(r_{ij}+\frac{\psi}{\rho^2}\bar h_{ij}\right)^2\\
 &+n\left[\frac{6(1+2t)}{5(1-t)}
       -\frac{6t(5-8t)}{(n+4)(1-t)(3-4t)}\right]\int_M\psi\\
\leq{}&\frac{6(1-t)}{n+4}\int_M(-\psi)_+(\bar f+H^2\rho^2)
        +\frac{3n(n+1)}2H^2\int_M\bar f\\
 &+H^2\rho^4\left(\frac95+\frac{6(n+8)}{(n+4)^2}
                          -\frac{nt}{2}\right)\Vol(M).
\end{aligned}
\end{equation}

\begin{lemma}\label{lem:D3-initial}
Let $n\geq4$ and let $M^n$ be a closed CMC Willmore hypersurface in
$\Sn^{n+1}$ with constant scalar curvature. Suppose
$|H|\leq\frac1{3\sqrt n}$. If
$n\leq\rho^2\leq\frac53n$, then $\rho^2=n$.
In dimension four, the same conclusion holds on the larger interval
$4\leq\rho^2\leq8$, and $M$ is a balanced Willmore torus.
\end{lemma}
\begin{proof}
In dimension four the scalar curvature is $12(1+H^2)-\rho^2\geq4$,
and the first three power sums of $h$ are constant by
\eqref{eq:willmore-reduced} and the hypotheses. By Tang and
Yan~\cite[Corollary~1.2]{TY23}, the principal curvatures are constant,
and four distinct values would force the scalar curvature to vanish.
Cartan's classification~\cite{Cartan39} excludes three values since
$3\nmid4$. Thus $\rho^2>0$ leaves exactly two values.
By Lemma~\ref{lem:lower-equality}, $\rho^2=4$ and $M$ is a Willmore
torus. It is balanced by \eqref{eq:product-mean-curvature} and
$|H|\leq\frac16$.

Let $n\geq5$ and suppose $n<\rho^2\leq\frac53n$, so that
$0<t\leq\frac25$. Suppose first that $t\leq\frac2{63}$.
By \eqref{eq:X} and \eqref{eq:baseline-algebra}
with $\epsilon=\frac1{12}$, we have
\[
\frac{\bar A-2\bar B}{t\rho^4}
\leq\left(\frac12+2t\right)\rho^2+\frac78 .
\]
Substituting this bound into \eqref{eq:Uoriginal} and using \eqref{eq:basic2}
and $\rho^2=\frac n{1-t}$, we obtain
\[
\begin{aligned}
 0\leq\frac{\sum\limits_{i,j,k,l}u_{ijkl}^2}{t\rho^6}
 &\leq 5t-\frac14+\frac32n(1-t)H^2\left(\frac12+2t\right)\\
 &\quad+\frac{1-t}{16}\left[-\frac3n+
 H^2\left(1+27t-\frac{3+21t}{n}\right)\right]\\
 &<5t-\frac14+\frac{1-t}{6}\left(\frac12+2t\right)
 =-\frac16+\frac{21t}{4}-\frac{t^2}{3}<0,
\end{aligned}
\]
since $1+27t<2$, $nH^2\leq\frac19$ and $\frac{21t}{4}\leq\frac16$.
Hence $\frac2{63}<t\leq\frac25$.

At a maximum of $\bar f$, \eqref{eq:D3-two-orthogonal-contraction}
with $v_i=a_{ii}$ gives
$\big|\sum\limits_i\bar\lambda_i a_{ii}^2\big|\leq\sqrt n\,\bar f$.
By \eqref{eq:D3-maximum-before-cap} and $\rho^2=\frac{n}{1-t}$, we obtain
\[
 \big[1+4(1-t)H^2\big]\bar f\leq\left[\frac{3-4t}{1-t}+11H^2-4\sqrt n\,|H|\right]\bar f\leq\frac{nt}{(1-t)^3}\big[1+4(1-t)H^2\big],
\]
since $\frac{3-4t}{1-t}-4\sqrt n\,|H|\geq1$.
Hence $\bar f\leq\frac{nt}{(1-t)^3}$ on $M$.
By $H^2\leq\frac1{45}$
and the spectral bound \eqref{eq:D3-cubic-radius}, we have
\begin{equation}\label{eq:D3-initial-inputs}
 \bar f+H^2\rho^2\leq\frac{n(t+\frac1{45})}{(1-t)^3},\qquad
 -Hh_{ii}\leq |H|\max_j|\bar\lambda_j|-H^2\leq\frac13 .
\end{equation}

Choose the normal so that $H\geq0$. By
\eqref{eq:negative-part-on-sublevel} and $\bar A+2\bar B\geq0$,
\begin{equation}\label{eq:D3-initial-negative}
 n\int_M(-\psi)_+
 \leq\frac{(1-t)^2}{3-4t}\left[
 \frac{4n|H|}{1-t}\int_M
 \left|\bar f_5+H\bar f_4+\frac{H\rho^4}{n}\right|
 +\frac{3H^2\rho^4}{1-t}\Vol(M)\right].
\end{equation}

By \eqref{eq:D3-initial-inputs}, we may apply
\eqref{eq:localized-signed-integral} with $\varepsilon=\frac13$ to
\eqref{eq:cubic-integral-reduction}. Multiply the resulting inequality
by $n(\frac43+\frac6{n+4})$ and add it to \eqref{eq:D3-common-fourth-order}.
By \eqref{eq:D3-initial-moment-bounds} applied to $\psi^2$, the coefficient
of $\int_M(-\psi)_+(\bar f+H^2\rho^2)$ on the right is
\[
 \frac{6(1-t)}{n+4}
 +\left(\frac43+\frac6{n+4}\right)\frac{1+2t}3
 =\frac{4(1+2t)}9+\frac{2(4-t)}{n+4}.
\]
Since $\frac1{n+4}\leq\frac19$ and $5-8t>0$, the coefficient of
$n\int_M\psi$ on the left satisfies
\[
\begin{aligned}
 &\frac{6(1+2t)}{5(1-t)}-\frac{6t(5-8t)}{(n+4)(1-t)(3-4t)}
 -\left(\frac43+\frac6{n+4}\right)
  \left[\frac3{5(1-t)}+\frac{t(1+2t)}{3(1-t)^2(3-4t)}\right]\\
 \geq&\frac{2t(24-71t+32t^2)}{15(1-t)^2(3-4t)}>0 .
\end{aligned}
\]
We may therefore use $\int_M\psi\geq-\int_M(-\psi)_+$.

Move the integral containing $\bar f_5$ to the right and take the
absolute value of its integrand. By \eqref{eq:D3-initial-inputs} and
\eqref{eq:D3-initial-negative}, the right-hand side is bounded by
\[
 \frac{3n(n+1)}2H^2\int_M\bar f
 +\left(\frac{15}{n+4}+\frac{24}{(n+4)^2}-\frac{nt}{2}\right)
   H^2\rho^4\Vol(M)
\]
plus the expression in square brackets in \eqref{eq:D3-initial-negative} multiplied by
\begin{equation}\label{eq:D3-initial-shared-factor}
 \frac{3(1-t)}{3-4t}
 +\frac{3(1-t)(16t-9)}{(n+4)(3-4t)^2}+\frac{1}{(3-4t)^2}
 \left(\frac{4(1+2t)}9+\frac{2(4-t)}{n+4}\right)
 \left[\frac{(t+\frac1{45})(3-4t)}{1-t}-t\right].
\end{equation}
Since
\[
 \frac{(t+\frac1{45})(3-4t)}{1-t}-t
 =\frac35-\frac{3(2-5t)(4-9t)+t}{45(1-t)}\leq\frac35
\]
and $3(1-t)(16t-9)+\frac65(4-t)\leq-\frac35(1-t)$,
\eqref{eq:D3-initial-shared-factor} is at most
\begin{equation}\label{eq:D3-initial-shared-bound}
 \frac{3(1-t)}{3-4t}+\frac{4(1+2t)}{15(3-4t)^2}
 \leq\frac{75}{49},
\end{equation}
since both terms increase with $t$ and $t\leq\frac25$.
For the coefficients of $\Vol(M)$ and the sum of squares on the left, we use
\[
\begin{aligned}
 \frac6{3-4t}-2-2t
 &=\frac{2t[3+8t(1-2t)]}{(3-4t)^2}
 \geq\frac{24t(1-2t)}{(n+4)(3-4t)^2},\\
 \frac23\left(\frac43+\frac6{n+4}\right)-\frac6{n+4}
 &=\frac89-\frac2{n+4}\geq\frac23 .
\end{aligned}
\]
Using \eqref{eq:D3-initial-shared-bound},
$\frac{15}{n+4}+\frac{24}{(n+4)^2}\leq2$ and
$Z(\frac1{3-4t})\geq0$, we obtain
\begin{equation}\label{eq:D3-initial-mixed-coefficient}
\begin{aligned}
 &\frac{t(1-2t)n^2(n+2+2t)}{(1-t)^3}\Vol(M)
    +\frac{2n}{3}\int_M\sum_{i,j}
         \left(r_{ij}+\frac{\psi}{\rho^2}\bar h_{ij}\right)^2\\
 \leq&\frac{300n|H|}{49(1-t)}
       \int_M\left|\bar f_5+H\bar f_4+\frac{H\rho^4}{n}\right|
       +\frac{3n(n+1)}{2}H^2\int_M\bar f\\
 & +H^2\rho^4\left(2-\frac{nt}{2}+\frac{225}{49(1-t)}\right)\Vol(M).
\end{aligned}
\end{equation}

Since $1-t\geq\frac35$, we have $\frac{300}{49(1-t)}\leq\frac{500}{49}$.
By \eqref{eq:forcingbound} and Young's inequality,
\[
 \frac{300n|H|}{49(1-t)}
 \left|\bar f_5+H\bar f_4+\frac{H\rho^4}{n}\right|
 \leq\frac{2n}{3}\sum_{i,j}\left(r_{ij}+\frac{\psi}{\rho^2}\bar h_{ij}\right)^2
     +\frac{93750}{2401}nH^2\bar f .
\]
Substituting this and \eqref{eq:D3-initial-inputs} into
\eqref{eq:D3-initial-mixed-coefficient} and using $\rho^2=\frac n{1-t}$ gives
\[
 t(1-2t)(n+2+2t)
 \leq H^2\Bigl[\Bigl(\tfrac{3(n+1)}2+\tfrac{93750}{2401}\Bigr)
 \Bigl(t+\tfrac1{45}\Bigr)+(1-t)\Bigl(2-\tfrac{nt}{2}\Bigr)+\tfrac{225}{49}\Bigr].
\]
The bracket exceeds $\frac32nt-\frac12nt(1-t)>0$.
Thus $H^2\leq\frac1{9n}$, $\frac{93750}{2401}<40$ and
$\frac{225}{49}<\frac{14}3$ give
\begin{equation}\label{eq:D3-initial-scalar-obstruction}
 9(n+2+2t)t(1-2t)+\frac{t(1-t)}2
 \leq \left(\frac32+\frac{83}{2n}\right)\left(t+\frac1{45}\right)
       +\frac{2(1-t)+\frac{14}{3}}{n}.
\end{equation}
The left side increases with $n$ and the right side decreases.
For $n=5$ their difference is a concave cubic in $t$ and is positive
at both $t=\frac2{63}$ and $t=\frac25$ by substitution.
This contradicts \eqref{eq:D3-initial-scalar-obstruction}. Hence, $\rho^2=n$.
\end{proof}

\section{Rigidity in dimensions five and higher}
\label{sec:ambient}

We first prove that four cubic integrals vanish and establish a lower bound for $\lambda_1(M)$. We then apply the Poincaré inequality to a symmetric trilinear form and use the fourth-order estimate in Lemma \ref{lem:square} to derive a contradiction.

Throughout this section $M^n$ is a closed Willmore hypersurface in
$\Sn^{n+1}$ with constant mean curvature and constant scalar curvature.
To exclude $H\ne0$, choose the unit normal so that $H>0$ and assume
\begin{equation}\label{eq:ambient-range}
 n\geq5,\qquad 0<H\leq\frac1{3\sqrt n},\qquad
 \frac53n\leq\rho^2\leq2n .
\end{equation}
Set
\begin{equation}\label{eq:ambient-parameters}
 f_j=\tr h^j=\sum_i\lambda_i^j,\qquad f_2=S=\rho^2+nH^2.
\end{equation}
By \eqref{eq:willmore-reduced}, \eqref{eq:simons-shifted} and \eqref{eq:basic1},
\begin{equation}\label{eq:ambient-basic}
 f_3=H(S+\rho^2),\quad
 \Delta h=(n-S)h+nH(h^2-I),\quad
 |\nabla h|^2=\rho^2(\rho^2-n).
\end{equation}

Let $\mathbf{x}$ be the position vector and $\nu$ the unit normal.

\begin{lemma}\label{lem:height-cubics}
Under \eqref{eq:ambient-range}, for any fixed $e\in\mathbb R^{n+2}$
the functions $f=\langle \mathbf{x},e\rangle$ and $g=\langle\nu,e\rangle$ satisfy
\begin{equation}\label{eq:height-cubics}
 \int_M f^3=\int_M f^2g=\int_M fg^2=\int_M g^3=0 .
\end{equation}
\end{lemma}
\begin{proof}
In a principal frame, the Codazzi equation and the constancy of $H$ and $S$ give
\begin{equation}\label{eq:height-codazzi}
 \sum_i h_{iji}=\sum_i h_{iij}=0,\qquad
 \sum_i(h^2)_{iji}=\sum_i(\lambda_i+\lambda_j)h_{iij}=0,
 \qquad 1\leq j\leq n.
\end{equation}
Differentiating $e=\nabla f+f\mathbf{x}+g\nu$ and using the Gauss and
Weingarten formulas together with \eqref{eq:height-codazzi}, we obtain
\begin{equation}\label{eq:height-derivatives}
\begin{aligned}
 \nabla^2 f&=gh-fI,& \nabla g&=-h\nabla f,\\
 \Delta f&=n(Hg-f),& \Delta g&=nHf-Sg .
\end{aligned}
\end{equation}
Integrating the second line of \eqref{eq:height-derivatives} over $M$
and using $S-nH^2=\rho^2>0$, we obtain
\[
 \int_M f=\int_M g=0 .
\]
With $h^0=I$ and $f_0=n$, set
\begin{equation}\label{eq:height-contractions}
 I_j=\int_M f^{3-j}g^j,\qquad
 Q_i=h^i(\nabla f,\nabla f)\qquad (0\leq i,j\leq3).
\end{equation}
By \eqref{eq:height-derivatives},
\[
 \sum_{j,k}(h^i)_{jk}(\nabla^2 f)_{jk}
 =g\,f_{i+1}-f\,f_i,\qquad i=0,1,2.
\]
For each $i$, we multiply this identity in turn by $f^2,fg,g^2$ and integrate
by parts. Using \eqref{eq:height-codazzi} and $\nabla g=-h\nabla f$, we obtain
\begin{equation}\label{eq:height-ibp}
 \begin{aligned}
  2\int_M fQ_i&=f_i I_0-f_{i+1}I_1,\\
  \int_M(gQ_i-fQ_{i+1})&=f_i I_1-f_{i+1}I_2,\\
  2\int_M gQ_{i+1}&=f_{i+1}I_3-f_i I_2 .
 \end{aligned}
\end{equation}
Since $Q_0=|e|^2-f^2-g^2$ and $\int_M f=\int_M g=0$,
\[
 \int_M fQ_0=-I_0-I_2,\qquad \int_M gQ_0=-I_1-I_3.
\]
Using the first line of \eqref{eq:height-ibp} for $i=0,1,2$, the second for $i=0,1$, and the third for $i=0$, we obtain
\begin{equation}\label{eq:height-three}
\begin{aligned}
 (n+2)I_0-nHI_1+2I_2&=0,\\
 -nHI_0+(S-2n-2)I_1+2nHI_2-2I_3&=0,\\
 -SI_0+(f_3-2nH)I_1+(2S-n)I_2+nHI_3&=0 .
\end{aligned}
\end{equation}

Contracting the covariant derivative of $\nabla^2 f=gh-fI$ and using
\eqref{eq:height-codazzi} gives
$\Delta\nabla f=h\nabla g-\nabla f=-(I+h^2)\nabla f$.
In $\Delta Q_1$ the terms containing $\nabla h$ vanish because
$\sum\limits_i h_{iij}=\sum\limits_i\lambda_i h_{iij}=0$.
By \eqref{eq:ambient-basic} and \eqref{eq:height-derivatives},
\begin{equation}\label{eq:height-laplacian-Q}
 \Delta Q_1=(n-S-2)Q_1+nH(Q_2-Q_0)-2Q_3
             +2(f_3g^2-2Sfg+nHf^2).
\end{equation}
Substituting \eqref{eq:height-laplacian-Q} into
$\int_M g\Delta Q_1=\int_M(nHf-Sg)Q_1$ and using $\int_M gQ_0=-I_1-I_3$, we obtain
\[
 0=\int_M\big[(n-2)gQ_1+nH(gQ_2-fQ_1)-2gQ_3\big]+3nHI_1+(nH+2f_3)I_3-4SI_2 .
\]
Multiplying by $-2$ and applying the first and third lines of
\eqref{eq:height-ibp} gives
\begin{equation}\label{eq:height-four}
 n^2H^2I_0-nH(S+6)I_1+[n(n-2)+n^2H^2+6S]I_2
 =[nH(n+S)+2f_3]I_3 .
\end{equation}

Replacing $e$ by $-e$ changes the sign of every $I_j$, so we may assume
$I_1\geq0$. Eliminating $I_0$ and $I_3$ from \eqref{eq:height-three}
and using \eqref{eq:ambient-basic}, we obtain
\[
 \left(2S-n+n^2H^2+\frac{n^2H^2+2S}{n+2}\right)I_2
 =\left[n+\frac{n+2}2(2n-\rho^2)-\frac{n^2H^2+2S}{n+2}\right]HI_1 .
\]
Since $2S-n>2n$, $\frac{n^2H^2+2S}{n+2}=nH^2+\frac{2\rho^2}{n+2}<5\leq n$
and $0\leq2n-\rho^2\leq\frac n3$, it follows that
\[
 0\leq I_2\leq\frac H2(1+2n-\rho^2)I_1\leq\frac{nH}2 I_1 .
\]
By the first two lines of \eqref{eq:height-three} and $nH^2\leq\frac19$,
\[
\begin{aligned}
 I_0&=\frac{nHI_1-2I_2}{n+2}\geq0,\\
 I_3&=\frac{S-2n-2}2I_1+nHI_2-\frac{nH}2 I_0\\
 &\leq\left[-1-\frac{2n-\rho^2}2
       +\frac{nH^2}2(2+2n-\rho^2)\right]I_1
 \leq-\frac89 I_1 .
\end{aligned}
\]
Since $I_0,I_2\geq0$ and $f_3=H(S+\rho^2)>3nH$, \eqref{eq:height-four} gives
\[
 0\geq\left[\frac89\bigl(nH(n+S)+2f_3\bigr)-nH(S+6)\right]I_1
 \geq\frac{nH}9(8n-S-6)I_1\geq0 .
\]
As $H>0$ and $S\leq2n+\frac19<8n-6$, we have $I_1=0$.
The bound on $I_2$ gives $I_2=0$, and \eqref{eq:height-three} then
gives $I_0=I_3=0$, proving \eqref{eq:height-cubics}.
\end{proof}

\begin{lemma}\label{lem:ambient-eigenvalue}
Under \eqref{eq:ambient-range}, with $\bar f$ as in
\eqref{eq:original-a-f}, we have
\begin{equation}\label{eq:ambient-radius}
 \bar f<\frac{49}{200}n\rho^2,\qquad \lambda_1(M)>\frac45 .
\end{equation}
Here $\lambda_1(M)$ denotes the first positive eigenvalue of $-\Delta$ on $M$.
\end{lemma}
\begin{proof}
Suppose $\max_M\bar f\geq\frac{49}{200}n\rho^2$. At a maximum point of
$\bar f$, label the principal curvatures so that
$\bar\lambda_1=\min\limits_i\bar\lambda_i$. Then
\[
 s=-\frac{\bar\lambda_1}{\sqrt n}>0,\qquad
 sI+\frac1{\sqrt n}\operatorname{diag}(\bar\lambda_i)\geq0 .
\]
By \eqref{eq:basic1} and \eqref{eq:original-a-f}, the restriction of this
quadratic form to the span of the orthonormal vectors
$(\frac1{\sqrt n})_i$, $(\frac{\bar\lambda_i}{\rho})_i$ and
$(\frac{a_{ii}}{\sqrt{\bar f}})_i$ has matrix
\[
 \begin{pmatrix}
 s&\frac{\rho}n&0\\
 \frac{\rho}n&s-\frac H{\sqrt n}&\frac{\sqrt{\bar f}}{\sqrt n\,\rho}\\
 0&\frac{\sqrt{\bar f}}{\sqrt n\,\rho}&
 s+\frac{\sum_i\bar\lambda_i a_{ii}^2}{\sqrt n\,\bar f}
 \end{pmatrix}\geq0 .
\]
The leading $2\times2$ minor is $\frac{a_{11}}n$, since
$a_{11}=ns^2-\sqrt n Hs-\frac{\rho^2}n$. Expanding the determinant gives
\begin{equation}\label{eq:ambient-schur}
 a_{11}\left(s+\frac{\sum_i\bar\lambda_i a_{ii}^2}{\sqrt n\,\bar f}\right)
 \geq\frac{s\bar f}{\rho^2}>0.
\end{equation}
The last diagonal entry is nonnegative, so $a_{11}>0$.
By \eqref{eq:D3-orthogonal-radius},
\[
 s^2a_{11}^2\leq s^2\bar f\left(\frac{n-1}n-\frac{ns^2}{\rho^2}\right)
 \leq\frac{(n-1)^2\rho^2\bar f}{4n^3}.
\]
Using $1-u\leq\frac1{4u}$ for $u>0$ in \eqref{eq:ambient-schur}, together with $\bar f\geq\frac{49}{200}n\rho^2$ and $\rho^2\leq2n$, we obtain
\[
 -\frac{\sum_i\bar\lambda_i a_{ii}^2}{\sqrt n\,\bar f}
 \leq s\left(1-\frac{\bar f}{\rho^2a_{11}}\right)
 \leq\frac{s\rho^2a_{11}}{4\bar f}
 \leq\frac{(n-1)\rho^3}{8n\sqrt{n\bar f}}
 \leq\frac{5\sqrt2(n-1)}{14n}.
\]
Moreover, dividing \eqref{eq:D3-maximum-before-cap} by $n\bar f$ gives
\[
 0\geq 2+11H^2-\frac{10\sqrt2(n-1)}{7\sqrt n}H
             -\frac{400}{49n}(1+2H^2).
\]
The derivative of the right-hand side with respect to $H$ is at most
$\frac1{\sqrt n}(\frac{22}3-\frac{40\sqrt2}7)<0$.
The minimum thus occurs at $H=\frac1{3\sqrt n}$. Hence, for $n\geq5$,
\[
 0\geq 2-\frac{10\sqrt2}{21}
       -\frac1n\left(\frac{3061}{441}-\frac{10\sqrt2}{21}\right)
       -\frac{800}{441n^2}
 \geq\frac{1189-840\sqrt2}{2205}>0,
\]
a contradiction.

Combining the first inequality in \eqref{eq:ambient-radius} with
\eqref{eq:D3-orthogonal-radius} gives
\[
 \frac{a_{ii}^2}{n^2}+\frac{49}{200n}\bar\lambda_i^2
 \leq\frac{49(n-1)\rho^2}{200n^2}.
\]
Multiplying by $\frac{44}{49}$ and completing the squares gives
\begin{equation}\label{eq:ambient-radius-test}
\begin{aligned}
 &\frac{44}{49}\left(\frac{a_{ii}}n-\frac{1911}{4400}\right)^2
       +\frac1n\left(\lambda_i-\frac{61H}{100}\right)^2\\
 \leq&\left(\frac{39}{100}\right)^2
       \left(\frac{49}{44}+\frac{H^2}n\right)+\frac{(11n+28)\rho^2}{50n^2}
 \leq \frac{83\rho^2+225}{250n}-\frac{49}{5000}.
\end{aligned}
\end{equation}
For the last inequality, use $\frac{H^2}n\leq\frac1{225}$ and
\[
\begin{aligned}
 \frac{83\rho^2+225}{250n}-\frac{49}{5000}-\frac{(11n+28)\rho^2}{50n^2}
 &=\frac{851}{5000}+\frac{(n-5)(28\rho^2-45n)}{250n^2}\\
 &\geq\frac{851}{5000}>
 \left(\frac{39}{100}\right)^2\left(\frac{49}{44}+\frac1{225}\right).
\end{aligned}
\]

For the eigenvalue estimate, set
\begin{equation}\label{eq:ambient-weights}
 L_{ij}=\frac{n-3}n-\frac{19H}{20}(\lambda_i+\lambda_j)
       +\frac9{20n}(\lambda_i^2+\lambda_i\lambda_j+\lambda_j^2).
\end{equation}
We claim that every smooth $\varphi$ satisfies
\begin{equation}\label{eq:ambient-weighted-bochner}
 \int_M\sum_{i,j}L_{ij}(\varphi_{ii}\varphi_{jj}-\varphi_{ij}^2)
 =\int_M\sum_{i\ne j}L_{ij}(1+\lambda_i\lambda_j)\varphi_i^2 .
\end{equation}
Indeed, consider the tensor with components
\[
\begin{aligned}
 20n\mathscr C_{ijkl}
 ={}&20(n-3)(\delta_{ij}\delta_{kl}-\delta_{il}\delta_{kj})-19nH(h_{ij}\delta_{kl}+\delta_{ij}h_{kl}-h_{il}\delta_{kj}-\delta_{il}h_{kj})\\
 &+9\bigl((h^2)_{ij}\delta_{kl}+\delta_{ij}(h^2)_{kl}
       -(h^2)_{il}\delta_{kj}-\delta_{il}(h^2)_{kj}
       +h_{ij}h_{kl}-h_{il}h_{kj}\bigr).
\end{aligned}
\]
In a principal frame, \eqref{eq:height-codazzi} and the Codazzi equation give
\[
 20n\sum_i\mathscr C_{ijkli}
 =9\bigl[(\lambda_k+\lambda_l)-(\lambda_k+\lambda_j)
             +\lambda_j-\lambda_l\bigr]h_{jkl}=0.
\]
In this frame $\mathscr C_{iikk}=-\mathscr C_{ikki}=L_{ik}$ for $i\ne k$,
and all other components vanish.
Integration by parts, the Ricci identity for $d\varphi$ and
\eqref{eq:gauss-prelim} give
\[
\begin{aligned}
 \int_M\sum_{i,j,k,l}\mathscr C_{ijkl}\varphi_{ij}\varphi_{kl}
 &=-\int_M\sum_{i\ne k}L_{ik}\varphi_i
       (\varphi_{kki}-\varphi_{ikk})\\
 &=\int_M\sum_{i\ne k}L_{ik}(1+\lambda_i\lambda_k)\varphi_i^2,
\end{aligned}
\]
which proves \eqref{eq:ambient-weighted-bochner}.

Let $-\Delta\varphi=\lambda_1(M)\varphi$ with $\varphi\not\equiv0$.
By \eqref{eq:original-a-f}, $h^2=Hh+a+\frac{\rho^2}n I$.
Thus \eqref{eq:ambient-weights} gives
\begin{equation}\label{eq:ambient-hessian-traces}
\begin{aligned}
 20\sum_{i,j}L_{ij}\varphi_{ii}\varphi_{jj}=&\left[\frac{20(n-3)}n+\frac{18\rho^2}{n^2}
       -\left(38-\frac{27}n\right)H^2\right](\Delta\varphi)^2
       +\frac9n\langle\bar h,\nabla^2\varphi\rangle^2\\
 &+\frac2n\Delta\varphi
       \left\langle 9a-(19n-18)H\bar h,\nabla^2\varphi\right\rangle .
\end{aligned}
\end{equation}
Completing the square in \eqref{eq:ambient-weights} and using $n\geq5$ and $nH^2\leq\frac19$, we obtain
\[
 L_{ij}=\frac{n-3}n-\frac{361}{540}nH^2
 +\frac{27}{20n}\left(\frac{\lambda_i+\lambda_j}2-\frac{19nH}{27}\right)^2
 +\frac9{80n}(\lambda_i-\lambda_j)^2>0.
\]
Thus $\sum\limits_{i,j}L_{ij}\varphi_{ij}^2\geq
\sum\limits_i L_{ii}\varphi_{ii}^2$.
By \eqref{eq:basic1} and \eqref{eq:original-a-f}, the vectors $(1)_i$,
$(\bar\lambda_i)_i$ and $(a_{ii})_i$ are mutually orthogonal.
Project $(\varphi_{ii})_i$ onto their span and
$\bigl((\lambda_i-\frac{19nH}{27})\varphi_{ii}\bigr)_i$ onto the span
of the first two. Using $\bar\lambda_i\lambda_i=a_{ii}+\frac{\rho^2}n$
and the first inequality in \eqref{eq:ambient-radius}, we obtain
\begin{equation}\label{eq:ambient-hessian-projections}
\begin{aligned}
 &\sum_i\varphi_{ii}^2
 \geq\frac{(\Delta\varphi)^2}n
 +\frac{\langle\bar h,\nabla^2\varphi\rangle^2}{\rho^2}
 +\frac{200\langle a,\nabla^2\varphi\rangle^2}{49n\rho^2},\\
 &\sum_i\left(\lambda_i-\frac{19nH}{27}\right)^2\varphi_{ii}^2\geq\frac1n
 \left\langle\bar h-\frac{19n-27}{27}HI,\nabla^2\varphi\right\rangle^2
 +\frac1{\rho^2}
 \left\langle a+\frac{\rho^2}n I-\frac{19nH}{27}\bar h,\nabla^2\varphi\right\rangle^2 .
\end{aligned}
\end{equation}
When $a=0$, projection onto the span of $I,\bar h$ suffices in both inequalities.

By \eqref{eq:original-a-f} and \eqref{eq:height-codazzi},
$\sum\limits_i\bar h_{iji}=\sum\limits_i a_{iji}=0$.
Integrating by parts with $-\Delta\varphi=\lambda_1(M)\varphi$ gives
\begin{equation}\label{eq:ambient-hessian-mixed}
 \int_M\Delta\varphi
 \begin{pmatrix}
  \Delta\varphi\\
  \langle\bar h,\nabla^2\varphi\rangle\\
  \langle a,\nabla^2\varphi\rangle
 \end{pmatrix}
 =\lambda_1(M)\int_M\sum_i\varphi_i^2
 \begin{pmatrix}
  1\\ \bar\lambda_i\\ a_{ii}
 \end{pmatrix}.
\end{equation}
Setting $j=i$ in \eqref{eq:ambient-weights} and completing the square gives
\begin{equation}\label{Lpsi}
 \sum_i L_{ii}\varphi_{ii}^2
 =\left(\frac{n-3}n-\frac{361}{540}nH^2\right)\sum_i\varphi_{ii}^2+\frac{27}{20n}\sum_i
 \left(\lambda_i-\frac{19nH}{27}\right)^2\varphi_{ii}^2 .
\end{equation}
Since $nH^2\leq\frac19$ and $n\geq5$,
\[
\begin{aligned}
 \left(\frac6{25}+\frac{27}{100(n-3)}\right)
  \left(\frac{n-3}n+\frac{1323}{4000}-\frac{361}{540}nH^2\right)
 \geq&\left(\frac6{25}+\frac{27}{100(n-3)}\right)
  \left(\frac{n-3}n+\frac{32}{125}\right)\\
 =&\frac{123}{500}+\frac{9(n-5)(77n-375)}{12500n(n-3)}
 >\frac{49}{200}.
\end{aligned}
\]
 Applying
\eqref{eq:ambient-hessian-traces}, \eqref{eq:ambient-hessian-projections} and \eqref{Lpsi} to the integrand on the left of \eqref{eq:ambient-weighted-bochner}, and
using the preceding estimate together with $\frac9{10}=2\cdot\frac{63}{40}-\frac94$, we obtain
\begin{equation}\label{eq:ambient-hessian-bound}
\begin{aligned}
 &\rho^2\sum_{i,j}L_{ij}(\varphi_{ii}\varphi_{jj}-\varphi_{ij}^2)\\
 \leq&\frac{\rho^2}{20n^2}
 \left\{(n-1)\bigl[20(n-3)-(38n-27)H^2\bigr]
        +\frac{9(2n-3)\rho^2}{n}\right\}(\Delta\varphi)^2\\
 &-\frac{\rho^2H}{10}\left(19-\frac{56}n+\frac{27}{n^2}\right)
       \Delta\varphi\,\langle\bar h,\nabla^2\varphi\rangle
       +\frac{n-3}n\left(\frac{9\rho^2}{20n}-1\right)
       \langle\bar h,\nabla^2\varphi\rangle^2\\
 &+\frac1{10}\left(\frac{9(n-3)\rho^2}{n^2}\Delta\varphi
       +19H\langle\bar h,\nabla^2\varphi\rangle\right)
       \langle a,\nabla^2\varphi\rangle\\
 &-\frac{200}{49n}\left(\frac{n-3}n+\frac{1323}{4000}
       -\frac{361}{540}nH^2\right)\langle a,\nabla^2\varphi\rangle^2\\[3pt]
\leq &\frac{\rho^2}{20n^2}
 \left\{(n-1)\bigl[20(n-3)-(38n-27)H^2\bigr]
        +\frac{9(2n-3)\rho^2}{n}\right\}(\Delta\varphi)^2\\
 &-\frac{\rho^2H}{10}\left(19-\frac{56}n+\frac{27}{n^2}\right)
       \Delta\varphi\,\langle\bar h,\nabla^2\varphi\rangle
       +\frac{n-3}n\left(\frac{9\rho^2}{20n}-1\right)
       \langle\bar h,\nabla^2\varphi\rangle^2\\
 &-\frac{9(n-3)\rho^2}{4n^2}\Delta\varphi\,
       \langle a,\nabla^2\varphi\rangle\\
 &+n\left(\frac6{25}+\frac{27}{100(n-3)}\right)
       \left(\frac{63(n-3)\rho^2}{40n^2}\Delta\varphi
       +\frac{19H}{20}\langle\bar h,\nabla^2\varphi\rangle\right)^2 .
\end{aligned}
\end{equation}
By \eqref{eq:ambient-range} ,
the coefficient of $\langle\bar h,\nabla^2\varphi\rangle^2$ after expanding
the last square in \eqref{eq:ambient-hessian-bound} satisfies
\[
 \frac{n-3}n\left(\frac{9\rho^2}{20n}-1\right)
 +\frac{361}{400}\left(\frac6{25}+\frac{27}{100(n-3)}\right)nH^2
 \leq-\frac1{25}+\frac{361}{9600}=-\frac{23}{9600}<0 .
\]
Omitting the nonpositive term in \(\langle\bar h,\nabla^2\varphi\rangle^2\) from \eqref{eq:ambient-hessian-bound}, we obtain, by integration and \eqref{eq:ambient-weighted-bochner}, \eqref{eq:ambient-hessian-mixed},
\begin{equation}\label{eq:ambient-eigenvalue-integral}
 0\geq\int_M\sum_i\mathscr Q_{\lambda_1(M)}
       \left(\frac{\lambda_i}{\sqrt n}\right)\varphi_i^2 ,
\end{equation}
where, for $\theta\in\mathbb R$,
\begin{equation}\label{eq:ambient-hessian-poly}
\begin{aligned}
 20\mathscr Q_\theta(y)
 =&\frac{n-3}n\left(\frac{20(n-1)}n-11y^2\right)-27y^4
    +\sqrt n Hy\left(1-\frac{13}n+47y^2\right)\\
 &+\frac{\rho^2}n\left[9\left(y^2+\frac1n\right)
    -\left(19-\frac{18}n\right)\sqrt n Hy\right]
    -\left(19-\frac9n\right)H^2\left(ny^2+1+\sqrt n Hy\right)\\
 &-\frac{\theta}n\Bigg\{
    \frac{n-1}{n^2}\left[20(n-3)-(38n-27)H^2\right]
    +\frac{9(7n-18)\rho^2}{n^3}\\
 &-2H\left(19-\frac{56}n+\frac{27}{n^2}\right)(\sqrt n\,y-H)
    -\frac{45(n-3)}n y\left(y-\frac H{\sqrt n}\right)\\
 &+\frac{63}{80}\left(\frac6{25}-\frac9{20n}\right)
    \left[\frac{63(n-3)\rho^2}{n^2}+76H(\sqrt n\,y-H)\right]\Bigg\}.
\end{aligned}
\end{equation}
By \eqref{eq:ambient-parameters}, \eqref{eq:ambient-basic} and
\eqref{eq:ambient-weights},
\begin{equation}\label{eq:ambient-curvature-poly}
 \mathscr Q_0\left(\frac{\lambda_i}{\sqrt n}\right)
 =\frac1n\sum_{j\ne i}L_{ij}(1+\lambda_i\lambda_j).
\end{equation}

Suppose $0<\lambda_1(M)\leq\frac45$. For each $i$, set
\[
 x=\frac1{\sqrt n}\left(\lambda_i-\frac{61H}{100}\right),
 \qquad \frac{\lambda_i}{\sqrt n}=x+\frac{61H}{100\sqrt n}.
\]
Dropping the first square in \eqref{eq:ambient-radius-test} gives
$x^2\leq\frac{83\rho^2+225}{250n}-\frac{49}{5000}$.
By \eqref{eq:ambient-hessian-poly}, $\mathscr Q_\theta(y)$ is affine in $\theta$.
Thus, to contradict \eqref{eq:ambient-eigenvalue-integral}, it suffices to show that
\[
 \mathscr Q_\theta\left(x+\frac{61H}{100\sqrt n}\right)>0
 \qquad\text{throughout this interval for }\theta=0,\frac45.
\]
By \eqref{eq:ambient-hessian-poly}, the difference between this polynomial
and the line joining its endpoint values is
$\frac{83\rho^2+225}{250n}-\frac{49}{5000}-x^2$ times
\[
\begin{aligned}
 &\frac{27}{20}\left[x+\left(\frac{61}{50n}-\frac{47}{54}\right)\sqrt n H\right]^2
     +\frac{30217}{100000}+\frac9{5000}\left(2-\frac{\rho^2}n\right)\\
 &+\frac{3(n-5)(77n-360)}{1000n^2}
 +\frac{9(n-3)}{4n^2}\left(\frac45-\theta\right)+\left[-\frac{157}{2160}-\frac{3767}{2000n}
       +\frac{27}{10}\left(\frac{61}{100n}\right)^2\right]nH^2\\
 \geq&\frac3{10}+\left(-\frac3{40}-\frac{19}{10n}+\frac1{n^2}\right)nH^2
 \geq\frac3{10}-\frac{21}{50}nH^2\geq\frac{19}{75}.
\end{aligned}
\]
At either endpoint, $x^2=\frac{83\rho^2+225}{250n}-\frac{49}{5000}$.
Expanding \eqref{eq:ambient-hessian-poly} in powers of $\sqrt n\,H$ gives
\begin{equation}\label{eq:ambient-endpoint-poly}
 \mathscr Q_\theta\left(x+\frac{61H}{100\sqrt n}\right)
 =B_0+nH^2B_2+n^2H^4B_4+\sqrt n\,Hx(B_1+nH^2B_3),
\end{equation}
where
\begin{equation}\label{eq:ambient-endpoint-coefficients}
\begin{aligned}
 20n^2B_0
 &=20(n-1)(n-3)\left(1-\frac{\theta}{n}\right)\\
 &\quad+9\rho^2\left[1-\theta\left(\frac{7n-18}{n^2}
   +\frac{441(n-3)}{80n}\left(\frac6{25}-\frac9{20n}\right)\right)\right]\\
 &\quad+nx^2\left[9\rho^2-(n-3)\left(11-\frac{45\theta}{n}\right)-27nx^2\right],\\[2pt]
 20n^2B_1
 &=n(n-13)-(19n-18)\rho^2+\frac{61}{50}\big[9\rho^2-11(n-3)\big]\\
 &\quad+\left(47n-\frac{1647}{25}\right)nx^2
   +\theta\left(\frac{5909n}{250}-\frac{30067}{400}+\frac{243}{10n}\right),\\[2pt]
 20n^2B_2
 &=\left(\frac{61}{100}\right)^2\left[\frac{9\rho^2-11(n-3)}n-162x^2\right]
   -(19n-9)(1+nx^2)\\
 &\quad+\frac{61}{100}\left[n-13-\left(19-\frac{18}n\right)\rho^2+141nx^2\right]\\
 &\quad+\theta\left[\frac{n-1}n\left(38-\frac{27}n\right)
   -\frac{39}{100}\left(\frac{5909}{250}-\frac{23047}{400n}-\frac{567}{20n^2}\right)\right],\\[2pt]
 20n^2B_3
 &=-\frac{111}{50}(19n-9)
   +\left(\frac{61}{100}\right)^2\left(141-\frac{1647}{25n}\right)<0,\\[2pt]
 20n^2B_4
 &=\left(\frac{61}{100}\right)^2\left[-\frac{161}{61}\left(19-\frac9n\right)
   +\frac{61}{100n}\left(47-\frac{1647}{100n}\right)\right]<0.
\end{aligned}
\end{equation}

For fixed $\frac{\rho^2}n$ and $\theta$, we use the identity
\[
\begin{aligned}
 p\left(\frac1n\right)
 &=\sum_{j=0}^4\frac{p_j}{n^j}
 =p\left(\frac15\right)+\left(\frac15-\frac1n\right)\sum_{j=0}^3\frac{c_j}{n^j},\\
 c_3&=-p_4,\qquad c_{j-1}=\frac{c_j}{5}-p_j\quad(j=3,2,1).
\end{aligned}
\]
For $p(\frac1n)=\frac13B_3-B_2$, \eqref{eq:ambient-endpoint-coefficients}
shows that each $p_j$ is affine in $\frac{\rho^2}n$.
Evaluating the recurrence at $\frac{\rho^2}n=\frac53,2$ and $\theta=0,\frac45$ gives
\[
 p\left(\frac15\right)\geq\frac7{25},\qquad
 c_0\geq\frac{19}{20},\qquad c_1\geq2,\qquad
 c_2\geq-\frac{16}5,\qquad c_3=\frac{76113}{40000}\theta\geq0.
\]
Since $x^2\leq\frac{4171}{5000}<1$, the pair $(nH^2,\sqrt n\,Hx)$ lies in
$[0,\frac19]\times[-\frac13,\frac13]$. On this rectangle the derivative of
the right-hand side of \eqref{eq:ambient-endpoint-poly} with respect to
$nH^2$, with $\sqrt n\,Hx$ fixed, satisfies
\[
\begin{aligned}
 B_2+2nH^2B_4+\sqrt n\,HxB_3
 &\leq B_2-\frac13B_3\\
 &\leq-\frac7{25}-\left(\frac15-\frac1n\right)
   \left(\frac{19}{20}+\frac2n-\frac{16}{5n^2}\right)
 \leq-\frac7{25}<0.
\end{aligned}
\]
By affinity in $\sqrt n\,Hx$, the minimum occurs at one of the corners
$(\frac19,\pm\frac13)$. Only $B_0$ contributes to the coefficient of
$(\frac{\rho^2}n)^2$, which by \eqref{eq:ambient-endpoint-coefficients} is
\[
 \frac1{20}\left[9\cdot\frac{83}{250}
    -27\left(\frac{83}{250}\right)^2\right]=\frac{747}{1250000}.
\]
Thus for either sign the polynomial
\[
 p\left(\frac1n\right)=B_0+\frac{B_2}9+\frac{B_4}{81}
    \pm\left(\frac{B_1}3+\frac{B_3}{27}\right)
    -\frac{747}{1250000}\left(2-\frac{\rho^2}n\right)^2
\]
again has coefficients affine in $\frac{\rho^2}n$. The same recurrence
at the four pairs of endpoint values gives
\[
 p\left(\frac15\right)>\frac3{1000},\qquad
 c_0\geq\frac{21}{10},\qquad c_1\geq-\frac{13}2,\qquad
 c_2\geq-\frac14,\qquad c_3\geq-\frac15.
\]
Hence, for $n\geq5$,
\begin{equation}\label{eq:ambient-endpoint-check}
\begin{aligned}
 B_0+\frac{B_2}9+\frac{B_4}{81}
    \pm\left(\frac{B_1}3+\frac{B_3}{27}\right)
 &\geq p\left(\frac1n\right)\\
 &\geq\frac3{1000}+\left(\frac15-\frac1n\right)
   \left(\frac{21}{10}-\frac{13}{2n}-\frac1{4n^2}-\frac1{5n^3}\right)
 \geq\frac3{1000}.
\end{aligned}
\end{equation}
By \eqref{eq:ambient-endpoint-check}, both endpoint values in
\eqref{eq:ambient-endpoint-poly} are positive. The polynomial lies above
the line joining them, so it is positive throughout the interval.
This contradicts \eqref{eq:ambient-eigenvalue-integral}, since
$\int_M|\nabla\varphi|^2=\lambda_1(M)\int_M\varphi^2>0$.
\end{proof}

Let $D$ denote the Euclidean connection on the trivial
bundle $M\times\mathbb R^{n+2}$.
To apply the Poincar\'e inequality componentwise, we extend $\nabla h$
at each point of $M$ to a symmetric trilinear form $\mathcal T$ on $\mathbb R^{n+2}$.
We choose the components involving $\mathbf{x}$ so that
$(D_l\mathcal T)_{\mathbf{x}ij}=(D_l\mathcal T)_{\mathbf{x}\mathbf{x}i}=0$.
The remaining coefficients are chosen to facilitate the estimates in
Proposition~\ref{prop:ambient-gap}.
Relative to $\mathbb R^{n+2}=T_pM\oplus\mathbb R\mathbf{x}\oplus\mathbb R\nu$,
we set
\begin{equation}\label{eq:ambient-tensor}
\begin{gathered}
 \mathcal T_{ijk}=h_{ijk},\qquad
 \mathcal T_{\mathbf{x}ij}=h_{ij},\qquad
 \mathcal T_{\nu ij}=\frac56\sum_p h_{ip}h_{pj}-\frac85\delta_{ij},\\
 \mathcal T_{\mathbf{x}\mathbf{x}\nu}=-2,\qquad \mathcal T_{\nu\nu\nu}=1.
\end{gathered}
\end{equation}
All components not obtained by symmetry from these are zero.
We integrate $\mathcal T$ componentwise in a fixed orthonormal basis of $\mathbb R^{n+2}$.
In a principal frame on $M$ set
\begin{equation}\label{eq:ambient-ABC}
 A=\sum_{i,j,k}\lambda_i^2h_{ijk}^2,\qquad
 B=\sum_{i,j,k}\lambda_i\lambda_j h_{ijk}^2,\qquad
 C=\sum_{i,j,k}\lambda_i h_{ijk}^2 .
\end{equation}

\begin{lemma}\label{lem:ambient-energy}
Assume \eqref{eq:ambient-range}. With the notation of \eqref{eq:ambient-parameters},
\eqref{eq:ambient-tensor} and \eqref{eq:ambient-ABC}, we have
\begin{equation}\label{eq:ambient-energy-lower}
 \int_M\mathcal T=0,\qquad
 \int_M\left(|D\mathcal T|^2-\frac45|\mathcal T|^2\right)>0 .
\end{equation}
Pointwise,
\begin{align}
 |\mathcal T|^2
 &=|\nabla h|^2-5S+\frac{25}{12}f_4+\frac{192}{25}n+13,
       \label{eq:ambient-norm}\\
 |D\mathcal T|^2
 &=\frac{61}{6}A+\frac{109}{6}B-(2n+9-S)|\nabla h|^2-3nHC\notag\\
 &\quad+\frac{25}{2}|h^3-3h|^2+\frac{25S+86}{12}f_4-8S^2
           +\frac{267}{25}nS\notag\\
 &\quad-\frac{991}{50}S-5nHf_3+\frac{48}5n^2H^2+\frac{24}{25}n .
       \label{eq:ambient-energy}
\end{align}
\end{lemma}
\begin{proof}
For a fixed $e\in\mathbb R^{n+2}$, let $f,g$ be as in
Lemma~\ref{lem:height-cubics} and $Q_i$ as in \eqref{eq:height-contractions}.
By \eqref{eq:height-cubics} and \eqref{eq:height-ibp},
\[
 \int_M fQ_i=\int_M gQ_i=0\qquad (i=0,1,2).
\]
Integrating $\operatorname{div}(Q_1\nabla f)$ and using
\eqref{eq:height-derivatives} gives
\[
 \int_M(\nabla h)(\nabla f,\nabla f,\nabla f)
 =\int_M\left[((n+2)f-nHg)Q_1-2gQ_2\right]=0 .
\]
Since $e=\nabla f+f\mathbf{x}+g\nu$, \eqref{eq:ambient-tensor} gives
\[
 \mathcal T(e,e,e)=(\nabla h)(\nabla f,\nabla f,\nabla f)+3fQ_1
 +3g\left(\frac56Q_2-\frac85Q_0\right)-6f^2g+g^3.
\]
Thus $\int_M\mathcal T(e,e,e)=0$ by \eqref{eq:height-cubics}, and
polarization gives $\int_M\mathcal T=0$. Counting permutations in
\eqref{eq:ambient-tensor}, we obtain
\[
 |\mathcal T|^2=|\nabla h|^2+3S
    +3\sum_i\left(\frac56\lambda_i^2-\frac85\right)^2+13\geq13.
\]
 Expanding the square gives \eqref{eq:ambient-norm}.
Applying the Poincar\'e inequality to each component of $\mathcal T$
in the fixed orthonormal basis of $\mathbb R^{n+2}$ and using
Lemma~\ref{lem:ambient-eigenvalue}, we obtain
\[
 \int_M|D\mathcal T|^2\geq\lambda_1(M)\int_M|\mathcal T|^2
 >\frac45\int_M|\mathcal T|^2 .
\]

Choose a local orthonormal frame with $\nabla e_i=0$ and
$h_{ij}=\lambda_i\delta_{ij}$ at the given point. Then
$D_l\mathbf{x}=e_l$, $D_l\nu=-\lambda_l e_l$ and
$D_le_i=\delta_{il}(\lambda_i\nu-\mathbf{x})$.

Differentiating \eqref{eq:ambient-tensor} gives, up to permutations of the three arguments,
\begin{equation}\label{eq:ambient-derivatives}
\begin{aligned}
 (D_l\mathcal T)_{ijk}
 &=h_{ijkl}+\sum_{\mathrm{cyc}(i,j,k)}\delta_{il}\delta_{jk}
    \left(\lambda_j+\frac85\lambda_i-\frac56\lambda_i\lambda_j^2\right),\\
 (D_l\mathcal T)_{\nu ij}
 &=\left[\frac56(\lambda_i+\lambda_j)+\lambda_l\right]h_{ijl},\\
 (D_l\mathcal T)_{\mathbf{x}\nu i}
 &=\left(\frac16\lambda_i^2-\frac25\right)\delta_{il},\\
 (D_l\mathcal T)_{\nu\nu i}
 &=\left(\frac53\lambda_i^3-\frac{21}5\lambda_i\right)\delta_{il}.
\end{aligned}
\end{equation}
The other components vanish. In particular,
$(D_l\mathcal T)_{\mathbf{x}ij}=h_{ijl}-h_{lij}=0$ and
$(D_l\mathcal T)_{\mathbf{x}\mathbf{x}i}=-2h_{il}+2h_{il}=0$.

By the Codazzi equation, the constancy of $H$ and \eqref{eq:constant-quadratic-hessian}--\eqref{eq:constant-cubic-hessian}
applied to $h$, a direct computation gives
\[
\begin{aligned}
 \sum_{i,j,k,l}(D_l\mathcal T)_{ijk}^2
 &=|\nabla^2h|^2-6|\nabla h|^2+10B
   +6\sum_i\left(\frac{13}5\lambda_i-\frac56\lambda_i^3\right)^2\\
   &+3\sum_{i,j}\left(\lambda_j+\frac85\lambda_i
                    -\frac56\lambda_i\lambda_j^2\right)^2 .
\end{aligned}
\]
By \eqref{eq:ambient-parameters},
\[
 3\sum_{i,j}\left(\lambda_j+\frac85\lambda_i-\frac56\lambda_i\lambda_j^2\right)^2
 =\frac{25}{12}Sf_4-8S^2+\frac{267}{25}nS-5nHf_3+\frac{48}5n^2H^2 .
\]
Substituting $\lambda_i=\bar\lambda_i+H$ in \eqref{eq:ambient-ABC} gives
\begin{equation}\label{eq:ambient-shift}
 A-2B=\bar A-2\bar B-2H\bar C-H^2|\nabla h|^2,\qquad
 C=\bar C+H|\nabla h|^2 .
\end{equation}
Since $|\nabla h|^2$ is constant by \eqref{eq:ambient-basic},
\eqref{eq:gradient-bochner} and \eqref{eq:ambient-shift} yield
\[
 |\nabla^2h|^2=3(A-2B)-(2n+3-S)|\nabla h|^2-3nHC .
\]
For the second row of \eqref{eq:ambient-derivatives}, symmetry gives
\[
 3\sum_{i,j,l}\left[\frac56(\lambda_i+\lambda_j)+\lambda_l\right]^2 h_{ijl}^2
 =3\left[\frac{25}{18}(A+B)+\frac{10}3B+A\right]=\frac{43}{6}A+\frac{85}{6}B .
\]
The remaining squares from the first, third and fourth rows of \eqref{eq:ambient-derivatives} give
\[
\begin{aligned}
 &6\left|\frac{13}5h-\frac56h^3\right|^2
   +6\left|\frac16h^2-\frac25I\right|^2
   +3\left|\frac53h^3-\frac{21}5h\right|^2=\frac{25}2|h^3-3h|^2+\frac{43}6f_4-\frac{991}{50}S+\frac{24}{25}n .
\end{aligned}
\]
Adding the four contributions gives \eqref{eq:ambient-energy}.
\end{proof}

Let $P$ be the trace-free part of $h^3-3h$ in \eqref{eq:ambient-energy}.
By \eqref{eq:original-a-f} and \eqref{eq:ambient-basic},
\begin{equation}\label{eq:ambient-polynomial}
 P=h^3-3\bar h-\frac{f_3}{n}I
  =(h+HI)a+\left(\frac Sn-3\right)\bar h .
\end{equation}
Since $a=h\bar h-\frac{\rho^2}nI$ is orthogonal to $I$ and $\bar h$,
contracting \eqref{eq:ambient-polynomial} with $h$ and $a$ gives
\begin{equation}\label{eq:ambient-traces}
\begin{aligned}
 \tr(hP)=f_4-Hf_3-3\rho^2=\bar f+\rho^2\left(\frac Sn-3\right),\quad f_5=\langle a,P\rangle+Hf_4+\frac{\rho^2}n f_3 .
\end{aligned}
\end{equation}
By \eqref{eq:ambient-ABC} and the symmetry of $h_{ijl}$,
\begin{equation}\label{eq:ambient-triples}
 \sum_{i,j,l}(\lambda_i+\lambda_j+\lambda_l)h_{ijl}^2=3C,\qquad
 \sum_{i,j,l}(\lambda_i+\lambda_j+\lambda_l)^2h_{ijl}^2=3(A+2B).
\end{equation}

\begin{lemma}\label{lem:ambient-identities}
Assume \eqref{eq:ambient-range} and use the notation of
\eqref{eq:original-a-f}, \eqref{eq:ambient-ABC} and \eqref{eq:ambient-polynomial}. Then
\begin{equation}\label{eq:ambient-laplacian}
\begin{aligned}
 \Delta\bar f
 &=5(A+2B)+\big(4n(1+H^2)-S\big)\bar f+4nH\langle a,P\rangle+\rho^2(n-\rho^2)\left(\frac{\rho^2}n+4H^2\right).
\end{aligned}
\end{equation}
Moreover, $\int_M\Omega=\int_M\mathcal B=0$, where
\begin{align}
 \Omega&=n|P|^2+nH\tr(hP^2)-\bigl(\tr(hP)\bigr)^2-3(A+2B)\notag\\
 &\quad+\frac1{12}\sum_{i,j,l}
       \bigl\{3(\lambda_i^2+\lambda_j^2+\lambda_l^2-6)^2
          +(\lambda_i+\lambda_j+\lambda_l)^4\bigr\}h_{ijl}^2,
       \label{eq:ambient-omega}\\
 \mathcal B&=n(1-H^2)\langle a,P\rangle
     +nH\left\{|P|^2+\left(3-\frac Sn\right)\tr(hP)\right\}
     -3C-H(2A+B-3|\nabla h|^2)\notag\\
 &\quad+\frac16\sum_{i,j,l}(\lambda_i+\lambda_j+\lambda_l)
       \bigl\{(\lambda_i+\lambda_j+\lambda_l)^2
               +\lambda_i^2+\lambda_j^2+\lambda_l^2-6\bigr\}h_{ijl}^2.
       \label{eq:ambient-polar}
\end{align}
\end{lemma}
\begin{proof}
By \eqref{eq:basic2}, \eqref{eq:original-a-f}, \eqref{eq:ambient-basic}
and \eqref{eq:ambient-shift},
\begin{equation}\label{eq:ambient-contractions}
 A-2B=S\bar f+\frac{\rho^4}n(\rho^2-n),\qquad
 2C=H\big(\rho^2(\rho^2-n)-n\bar f\big).
\end{equation}
Since $f_3$ is constant, \eqref{eq:ambient-basic} and \eqref{eq:ambient-traces} give
\[
\begin{aligned}
 \Delta\bar f=\Delta f_4
 &=8A+4B+4(n-S)f_4+4nH(f_5-f_3)\\
 &=5(A+2B)+3(A-2B)+4nH\langle a,P\rangle+4(n-\rho^2)\left(\bar f+\frac Sn\rho^2\right).
\end{aligned}
\]
Substituting \eqref{eq:ambient-contractions} gives \eqref{eq:ambient-laplacian}.

Differentiating $P$ and $a$ as in \eqref{eq:Rderivative} gives
\[
 P_{ijl}=(\lambda_i^2+\lambda_i\lambda_j+\lambda_j^2-3)h_{ijl},
 \qquad a_{ijl}=(\lambda_i+\lambda_j-H)h_{ijl}.
\]
By \eqref{eq:codazzi-prelim} and \eqref{eq:constant-traces-first},
$\sum\limits_j P_{ijj}=\sum\limits_j a_{ijj}=0$. By \eqref{eq:cyclicpoly} with $c=1$,
\[
 \frac13\sum_{\mathrm{cyc}(i,j,l)}P_{ijl}P_{ilj}
 =\left\{\frac14(\lambda_i^2+\lambda_j^2+\lambda_l^2-6)^2
       +\frac1{12}(\lambda_i+\lambda_j+\lambda_l)^4
       -(\lambda_i+\lambda_j+\lambda_l)^2\right\}h_{ijl}^2.
\]
Since $\tr P=0$, the Gauss equation \eqref{eq:gauss-prelim} gives
\begin{equation}\label{eq:ambient-gauss}
 \sum_{i<j}(1+\lambda_i\lambda_j)(P_{ii}-P_{jj})^2
 =n|P|^2+nH\tr(hP^2)-\bigl(\tr(hP)\bigr)^2 .
\end{equation}
Thus \eqref{eq:weitzenbock} and \eqref{eq:ambient-triples} give $\int_M\Omega=0$.

Apply \eqref{eq:weitzenbock} and \eqref{eq:ambient-gauss} to $P\pm a$,
which are trace-free and diagonal in a principal frame.
Subtracting and dividing by four, we obtain from $\tr(ha)=0$ and \eqref{eq:ambient-polynomial}
\[
 0=\int_M\left\{\sum_{i,j,l}P_{ijl}a_{ilj}
   +n(1-H^2)\langle a,P\rangle
   +nH\left[|P|^2+\left(3-\frac Sn\right)\tr(hP)\right]\right\}.
\]
Averaging first over $i\leftrightarrow l$ and then cyclically in $i,j,l$,
we obtain by \eqref{eq:ambient-ABC} and \eqref{eq:ambient-triples}
\[
\begin{aligned}
 \sum_{i,j,l}P_{ijl}a_{ilj}
 &=\frac12\sum_{i,j,l}
       \bigl\{\lambda_i^2+\lambda_j^2+\lambda_l^2
               +\lambda_j(\lambda_i+\lambda_j+\lambda_l)-6\bigr\}
       (\lambda_i+\lambda_l-H)h_{ijl}^2\\
 &=\frac16\sum_{i,j,l}(\lambda_i+\lambda_j+\lambda_l)
       \bigl\{(\lambda_i+\lambda_j+\lambda_l)^2
               +\lambda_i^2+\lambda_j^2+\lambda_l^2-6\bigr\}h_{ijl}^2\\
 &\quad-3C-H(2A+B-3|\nabla h|^2).
\end{aligned}
\]
Hence $\int_M\mathcal B=0$ by \eqref{eq:ambient-polar}.
\end{proof}

\begin{proposition}\label{prop:ambient-gap}
No closed Willmore hypersurface with constant mean curvature and
constant scalar curvature in $\Sn^{n+1}$ satisfies \eqref{eq:ambient-range}.
\end{proposition}
\begin{proof}
Suppose that \eqref{eq:ambient-range} holds. By the divergence theorem and
Lemma~\ref{lem:ambient-identities},
$\int_M\Delta\bar f=\int_M\Omega=\int_M\mathcal B=0$.
Since $H$ is constant, \eqref{eq:ambient-energy-lower} allows us to fix
a point of $M$ at which
\begin{equation}\label{eq:ambient-combination}
 0<|D\mathcal T|^2-\frac45|\mathcal T|^2
       -\frac{81}{10}\Delta\bar f-7\Omega+\frac{162H}{5(1-H^2)}\mathcal B .
\end{equation}
All subsequent estimates are made at this point.

By \eqref{eq:ambient-polynomial}, $h^3-3h=P+\frac{f_3-3nH}{n}I$ and $\tr P=0$. Hence
\begin{equation}\label{eq:ambient-expanded}
 |h^3-3h|^2=|P|^2+\frac{(f_3-3nH)^2}{n}.
\end{equation}
Using \eqref{eq:parameters}, \eqref{eq:ambient-traces} and $S=\rho^2+nH^2$, set
\begin{equation}\label{eq:ambient-scale}
 k:=\frac{\rho^2-n}{n}=\frac{t}{1-t},\qquad
 z:=\frac{\tr(hP)}{\rho^2}=\frac{\bar f}{\rho^2}+k+H^2-2 .
\end{equation}
Then $\frac23\leq k\leq1$ and $H^2\leq\frac1{9n}\leq\frac1{45}$.
By \eqref{eq:ambient-basic}, \eqref{eq:ambient-shift}, \eqref{eq:ambient-traces},
\eqref{eq:ambient-contractions} and \eqref{eq:ambient-scale},
\begin{equation}\label{eq:ambient-normalized-traces}
\begin{aligned}
 \frac{|\nabla h|^2}{n\rho^2}&=k,&
 \frac{f_3}n&=H(2+2k+H^2),\\
 \frac{f_4}n&=(1+k)(z+3)+H^2(2+2k+H^2),&
 \frac{2\bar C}{n\rho^2}&=-H(2+z-H^2).
\end{aligned}
\end{equation}
By \eqref{eq:original-a-f}, \eqref{eq:ambient-polynomial} and \eqref{eq:ambient-scale},
both $P-z\bar h$ and $a$ are orthogonal to $I$ and $\bar h$. Thus
\[
 |P-z\bar h|^2=|P|^2-\rho^2z^2,\qquad
 \langle a,P-z\bar h\rangle=\langle a,P\rangle .
\]
Since $\bar f_4=(z+3)\rho^2$ by \eqref{eq:original-a-f} and \eqref{eq:ambient-scale},
\eqref{eq:QJ} and \eqref{eq:Jidentity} give
\[
 r_{ij}+\frac{\psi}{\rho^2}\bar h_{ij}=P_{ij}-z\bar h_{ij}-3Ha_{ij},
 \qquad
 \bar f_5+H\bar f_4+\frac{H\rho^4}{n}=\langle a,P\rangle-3H\bar f .
\]
Substitute \eqref{eq:Uexact} into \eqref{eq:squarefinal} with $\beta=6$ and
divide by $n\rho^2$. By \eqref{eq:ambient-scale}--\eqref{eq:ambient-normalized-traces}
and the preceding identities, we obtain
\begin{equation}\label{eq:ambient-fourth-bound}
\begin{aligned}
 &\frac1{n\rho^2}\left(-\frac35\Delta\bar f
             -\frac{6n}{n+4}|P|^2+\frac{12}5nH\langle a,P\rangle\right)\\
 \leq&-nk(1-k)+\frac{24(1-k)(z+1-k)}{n+4}
       +\frac65\bigl((1+3k)z+(2+5k)(1-k)\bigr)\\
 &+H^2\Bigg[\left(\frac{3n}2+\frac65-\frac{24}{n+4}\right)(2-k-H^2+z)+\left(\frac95+\frac6{n+2}\right)(1+k)
       -\frac{n(n+16)k}{2(n+4)}\Bigg].
\end{aligned}
\end{equation}

In \eqref{eq:ambient-combination}, write
$-\frac{81}{10}\Delta\bar f
=\frac32(-\frac35\Delta\bar f)-\frac{36}5\Delta\bar f$.
When we substitute \eqref{eq:ambient-fourth-bound}, \eqref{eq:ambient-laplacian}
and \eqref{eq:ambient-polar} into \eqref{eq:ambient-combination}, the terms
in $nH\langle a,P\rangle$ arising from these three formulas cancel, since
\[
 -\frac32\cdot\frac{12}5nH\langle a,P\rangle
 -\frac{36}5\cdot4nH\langle a,P\rangle
 +\frac{162H}{5(1-H^2)}\,n(1-H^2)\langle a,P\rangle=0 .
\]
By \eqref{eq:willmore-reduced} and \eqref{eq:original-a-f},
$\tr(h\bar h^2)=f_3-2HS+nH^3=0$ and $\tr(h\bar h P)=\langle a,P\rangle$.
Applying \eqref{eq:D3-two-orthogonal-contraction} to the diagonal entries of $P-z\bar h$ gives
\[
\begin{aligned}
 H\tr(hP^2)
 &=2zH\langle a,P\rangle+H\tr\bigl(h(P-z\bar h)^2\bigr)\\
 &\geq 2zH\langle a,P\rangle+
 H\left(H-\rho\sqrt{\frac{n-2}{2n}}\right)|P-z\bar h|^2 .
\end{aligned}
\]
Using $H\rho\leq\frac{\sqrt2}3$, $\sqrt{1-\frac2n}\leq1-\frac1n-\frac1{2n^2}$
and $\frac{162}{5(1-H^2)}\leq\frac{729}{22}<\frac{100}3$, we have
\[
\begin{aligned}
 &7\left(1+H^2-H\rho\sqrt{\frac{n-2}{2n}}\right)
           -\frac{25}{2n}-\frac{162H^2}{5(1-H^2)}-\frac9{n+4}\\
 \geq&\frac{14}3-\frac{707}{54n}
         +\frac7{6n^2}-\frac9{n+4}
 \geq\frac{739}{675}>\frac{49}{45}.
\end{aligned}
\]
To estimate the right-hand side of \eqref{eq:ambient-combination}, use
$\tr(hP)=\rho^2z$ from \eqref{eq:ambient-scale} and
$|P|^2=|P-z\bar h|^2+\rho^2z^2$.
By \eqref{eq:ambient-energy}, \eqref{eq:ambient-omega}, \eqref{eq:ambient-polar},
\eqref{eq:ambient-expanded} and \eqref{eq:ambient-fourth-bound}, after division
by $n\rho^2$ the scalar terms from $|P|^2$ and $\tr(hP)$ sum to
\[
\begin{aligned}
 &\left(\frac{25}{2n}+\frac9{n+4}-7\right)z^2+7(1+k)z^2
     +\frac{162H^2z}{5(1-H^2)}\left(z+3-\frac Sn\right)\\
 =&\left(7k+\frac{25}{2n}+\frac9{n+4}\right)z^2
      +\frac{162H^2z}{5(1-H^2)}(2-k-H^2+z).
\end{aligned}
\]
Since $\langle a,\bar h\rangle=0$ and $|a|^2=\bar f$ by \eqref{eq:original-a-f},
we complete the square and use $nH^2\leq\frac19$ to obtain
\begin{equation}\label{eq:ambient-projection-square}
\begin{aligned}
 &-\frac{49}{45}|P-z\bar h|^2-14zH\langle a,P\rangle\\
 &=45H^2\bar f z^2-\frac1{45}\left|7(P-z\bar h)+45zHa\right|^2
 \leq\frac5n\bar f z^2 .
\end{aligned}
\end{equation}

Substituting \eqref{eq:ambient-scale} into \eqref{eq:ambient-contractions} gives
\begin{equation}\label{eq:ambient-weighted-sums}
\begin{aligned}
 \frac{A-2B}{n\rho^2}-4k&=(1+k+H^2)z+(1+H^2)(2-2k-H^2),\\
 \frac{2C}{n\rho^2}&=-H(z+2-2k-H^2).
\end{aligned}
\end{equation}
By \eqref{eq:ambient-normalized-traces}, $|\nabla h|^2=kn\rho^2>0$.
Since $H^2\leq\frac1{45}$,
\[
 \left(\frac17+\frac37\right)\left(\frac{27}{5(1-H^2)}\right)^2
 \leq\frac47\left(\frac{243}{44}\right)^2<\frac{35}2 .
\]
Two applications of Young's inequality give
\[
\begin{aligned}
 &\frac{27H(\lambda_i+\lambda_j+\lambda_l)}{5(1-H^2)}
 \left\{\lambda_i^2+\lambda_j^2+\lambda_l^2+(\lambda_i+\lambda_j+\lambda_l)^2
       -\frac{6(A+B)}{|\nabla h|^2}\right\}\\
 \leq&\frac74\left(\lambda_i^2+\lambda_j^2+\lambda_l^2
                   -\frac{3A}{|\nabla h|^2}\right)^2+\frac7{12}\left((\lambda_i+\lambda_j+\lambda_l)^2
                   -\frac{3(A+2B)}{|\nabla h|^2}\right)^2
       +\frac{35}2H^2(\lambda_i+\lambda_j+\lambda_l)^2 .
\end{aligned}
\]
Multiplying by $h_{ijl}^2$ and summing over $i,j,l$, we obtain from
\eqref{eq:ambient-ABC} and \eqref{eq:ambient-triples}
\begin{equation}\label{eq:ambient-weighted-squares}
\begin{aligned}
 &\sum_{i,j,l}\Bigg\{-\frac74(\lambda_i^2+\lambda_j^2+\lambda_l^2-6)^2
                  -\frac7{12}(\lambda_i+\lambda_j+\lambda_l)^4\\
 &\qquad+\frac{27H(\lambda_i+\lambda_j+\lambda_l)}{5(1-H^2)}
       \bigl((\lambda_i+\lambda_j+\lambda_l)^2
              +\lambda_i^2+\lambda_j^2+\lambda_l^2-6\bigr)\Bigg\}h_{ijl}^2\\
 \leq&-\frac{21}{4|\nabla h|^2}
           \left\{3(A-2|\nabla h|^2)^2+(A+2B)^2\right\}+\frac{486HC(A+B-|\nabla h|^2)}{5(1-H^2)|\nabla h|^2}
       +\frac{105}2H^2(A+2B).
\end{aligned}
\end{equation}
To apply \eqref{eq:ambient-weighted-sums}, write
\[
\begin{aligned}
 4(A+B-|\nabla h|^2)&=3(A+2B)+(A-2B-4|\nabla h|^2),\\
 4(2A+B-3|\nabla h|^2)&=5(A+2B)+3(A-2B-4|\nabla h|^2),\\
 \frac{61A+109B}{6}&=\frac{77}{8}(A+2B)+\frac{13}{24}(A-2B).
\end{aligned}
\]
Substitute \eqref{eq:ambient-norm}--\eqref{eq:ambient-energy} and
\eqref{eq:ambient-laplacian}--\eqref{eq:ambient-polar} into
\eqref{eq:ambient-combination}, using \eqref{eq:ambient-expanded} for $|h^3-3h|^2$.
Apply \eqref{eq:ambient-fourth-bound} and \eqref{eq:ambient-projection-square}
with factors $\frac32n\rho^2$ and $n$, respectively, and use
\eqref{eq:ambient-weighted-squares} for the sum over $i,j,l$.
By \eqref{eq:ambient-scale}, \eqref{eq:ambient-normalized-traces} and
\eqref{eq:ambient-weighted-sums}, the coefficient of $-(A+2B)$
outside the squares satisfies
\[
\begin{aligned}
 &36-\frac{77}8-21-\frac{105}2H^2+
 \frac{81H^2}{20(1-H^2)}\left(1+\frac{9\bar f}{k\rho^2}\right)\geq\frac{43}8-\frac{105}2H^2\geq\frac{101}{24}>\frac{21}5 .
\end{aligned}
\]
Since $A+2B\geq0$ by \eqref{eq:ambient-triples}, \eqref{eq:ambient-combination} yields
\begin{equation}\label{eq:ambient-full-comparison}
\begin{aligned}
 0<&\,n\rho^2\left[G_0+G_1z+\left(G_2+\frac{5\bar f}{n\rho^2}\right)z^2\right]\\
 &-\frac{21}{4|\nabla h|^2}
       \left\{3(A-2|\nabla h|^2)^2+(A+2B)^2\right\}
       -\frac{21}5(A+2B),
\end{aligned}
\end{equation}
where $G_2$, $G_1$ and $G_0$ are given by
\begin{gather}
\begin{aligned}
 G_2={}&7k+\frac{25}{2n}+\frac9{n+4}
       +\frac{81H^2(5k-3-3H^2)}{20k(1-H^2)},\\
 G_1={}&-\frac{39}{20}+\frac{11}{2n}+
       \left(\frac{36}{n+4}-\frac{609}{40}\right)(1-k)+\frac{15nH^2}4
       +H^2\Bigg\{-\frac{687}{40}-\frac{36}{n+4}\\
 &\qquad+\frac{81}{10}\left(\frac{2+2k+5H^2}{2(1-H^2)}
           +\frac{(5k-3-3H^2)(2-k-H^2)}{k(1-H^2)}\right)\Bigg\},
\end{aligned}\label{eq:ambient-quadratic}\\
\begin{aligned}
 G_0={}&-\frac{34}{75}+\frac{5nH^2}4(2-3H^2)
 -(1-k)\left(\frac{302}{15}+\frac{9n(1-k)}{n+4}+\frac{5n}2 k-5nH^2\right)\\
 &+\frac1n\left\{\frac{17}{25}
  +\frac1{1+k}\left[-\frac{648}{125}-\frac{57H^2}{100}
          +\frac{5H^2}{12}(2+2k+H^2)-\frac{52}{5n}\right]\right\}\\
 &+H^2\Bigg\{\frac{280-99k-27H^2}{10}
          +\frac{9(1+k)}{n+2}-\frac{36(2-2k-H^2)}{n+4}
          +\frac{132}{25(1+k)}\\
 &-\frac{2k-1+H^2}{12(1+k)}
       \left[60+\frac{31}{10}(1+k)-25H^2-\frac{61+150(2k-1+H^2)}n\right]\\
 &-\frac{7H^2}{4(1+k)}
          -\frac{243(1+H^2)}{20k(1-H^2)}(2-2k-H^2)^2\Bigg\}.
\end{aligned}\label{eq:ambient-zero}
\end{gather}
We shall show that the right-hand side of \eqref{eq:ambient-full-comparison} is strictly negative, thereby obtaining a contradiction.
To estimate $G_2$ and $G_1$, we use $\frac23\leq k\leq1$ and $H^2\leq\frac1{45}$ to obtain
\begin{equation}\label{eq:ambient-two-sided}
\begin{aligned}
 \frac{2k}3
 &\leq\frac{(5k-3-3H^2)(2-k-H^2)}{k(1-H^2)}
 \leq\frac{(5k-3-3H^2)(2-k)}{k(1-H^2)}\\
 &=2-\frac{(6-5k)(1-k+H^2)}{k(1-H^2)}\leq2 .
\end{aligned}
\end{equation}
By \eqref{eq:ambient-two-sided} and
$1+k\leq\frac{2+2k+5H^2}{2(1-H^2)}\leq\frac{185}{88}$,
the expression in braces for $G_1$ in \eqref{eq:ambient-quadratic} is less than $17$
and at least
\[
 -\frac{847}{40}+\frac{81}{10}\left(1+k+\frac{2k}3\right)
 =-13(1-k)+\frac{20k-3}{40}>-13(1-k).
\]
Since $\frac{5k-3-3H^2}{k(1-H^2)}\leq\frac2{2-k}\leq2$
by \eqref{eq:ambient-two-sided} and $nH^2\leq\frac19$, we obtain
\begin{equation}\label{eq:ambient-linear-bounds}
 G_2\leq\frac{267}{25},\qquad
 -\frac{39}{20}+\frac{11}{2n}+
 \left(\frac{36}{n+4}-\frac{621}{40}\right)(1-k)
       +\frac{15nH^2}4\leq G_1\leq-\frac1{18}.
\end{equation}

In \eqref{eq:ambient-zero}, the first square bracket is at most
$-\frac{51}{10}-\frac{52}{5n}$ and the second is positive.
Since $\frac{36H^2}{n+4}\leq\frac4{45}$, the expression in braces multiplying
$H^2$ is bounded above by
\[
 \frac{91}5+\frac{99}{10}(1-k)+\frac{18}n
 -\frac{72(1-k)}{n+4}+\frac{132}{25(1+k)}>0 .
\]
By $H^2\leq\frac1{9n}$ and $\frac{51}{10}-\frac19\cdot\frac{132}{25}>\frac92$,
the last two terms of \eqref{eq:ambient-zero} sum to at most
\[
\begin{aligned}
 &\frac1n\left[\frac{11}4+\frac98(1-k)+\frac2n
       -\frac{8(1-k)}{n+4}-\frac1{1+k}\left(\frac92+\frac{52}{5n}\right)\right]\\
 \leq&\frac1{2n}-\frac{16}{5n^2}-\frac{7(1-k)}{n^2}
 \leq\frac5{256}-\frac{7(1-k)}{n^2},
\end{aligned}
\]
where $\frac1{1+k}\geq\frac{3-k}4$ and $\frac8{n+4}\geq\frac{22}{5n}$.
Since $k\geq\frac23$ and $\frac{9n}{n+4}\geq5$,
\[
 \frac{5n}2k+\frac{9n(1-k)}{n+4}+\frac7{n^2}
 \geq\frac{5(n+1)}3+\frac7{n^2}\geq\frac{257}{25}.
\]
Substituting these bounds into \eqref{eq:ambient-zero} and using
$nH^2\leq\frac19$, we obtain
\begin{equation}\label{eq:ambient-constant}
 G_0\leq-\frac{43}{100}+\frac{5nH^2}2-\frac{2983}{100}(1-k) .
\end{equation}

Suppose first that $z\geq0$. Since $A+2B\geq0$ and $k\leq1$,
\eqref{eq:ambient-weighted-sums} gives
\[
\begin{aligned}
 \frac{4(A-2|\nabla h|^2)^2}{n^2\rho^4}
 &\geq\left(\frac{A-2B}{n\rho^2}-4k\right)_+^2\\
 &\geq\bigl[(1+k+H^2)z-H^2(1+H^2)\bigr]_+^2\\
 &\geq(1+k+H^2)^2z^2-2H^2(1+k+H^2)(1+H^2)z .
\end{aligned}
\]
By \eqref{eq:ambient-radius}, $\frac{5\bar f}{n\rho^2}<\frac{49}{40}$.
Dividing \eqref{eq:ambient-full-comparison} by $n\rho^2$ and using
\eqref{eq:ambient-linear-bounds}, \eqref{eq:ambient-constant},
\mbox{$\frac{(1+k+H^2)^2}k\geq4$} and
\mbox{$\frac{1+k+H^2}k\leq\frac{38}{15}$}, we obtain
\[
 0<-\frac3{20}+\frac z2-3z^2
   =-3\left(z-\frac1{12}\right)^2-\frac{31}{240}<0 .
\]

For $z<0$, set $\tau=-\frac z{2-k}$. By \eqref{eq:ambient-scale},
$0\leq\frac{\bar f}{\rho^2}=(2-k)(1-\tau)-H^2$, so $0<\tau<1$.
We shall bound the right-hand side of \eqref{eq:ambient-full-comparison}
by a linear combination of $(1-\tau)^2$, $\tau(1-\tau)$ and $\tau^2$ with strictly
negative coefficients. Completing the squares in \eqref{eq:ambient-full-comparison} gives
\begin{equation}\label{eq:ambient-negative-squares}
\begin{aligned}
 &-\frac{21}{4|\nabla h|^2}
       \left\{3(A-2|\nabla h|^2)^2+(A+2B)^2\right\}-\frac{21}5(A+2B)\\
 \leq&\frac{99\tau+9}{10}(A-2B-4|\nabla h|^2)
        +\left(9\tau^2+\frac3{25}(1+\tau)^2\right)|\nabla h|^2 .
\end{aligned}
\end{equation}
In \eqref{eq:ambient-negative-squares}, the right-hand side minus the left-hand side is
\[
\begin{aligned}
 &\frac{63}{4|\nabla h|^2}
    \left(A-\frac{2(34-11\tau)}{35}|\nabla h|^2\right)^2\\
 &+\frac{21}{4|\nabla h|^2}
    \left(A+2B-\frac{2(13\tau-2)}{35}|\nabla h|^2\right)^2
    +\frac{21}{10}(1-\tau)(A+2B)\geq0 .
\end{aligned}
\]
By \eqref{eq:ambient-weighted-sums},
\[
 \frac{A-2B}{n\rho^2}-4k=-(1+k)(2-k)\tau+2(1-k)
       -H^2\bigl((2-k)\tau+2k-1+H^2\bigr).
\]
Substitute \eqref{eq:ambient-negative-squares} into \eqref{eq:ambient-full-comparison}
and divide by $n\rho^2$. By \eqref{eq:ambient-quadratic} and
\eqref{eq:ambient-two-sided}, the terms in $H^2\tau^2$ satisfy
\[
 H^2(2-k)\tau^2
 \left[\frac{81(5k-3-3H^2)(2-k)}{20k(1-H^2)}-\frac{99}{10}\right]
 \leq-\frac95 H^2(2-k)\tau^2<0 .
\]

The remaining terms from $-H^2((2-k)\tau+2k-1+H^2)$ are nonpositive.
We use \eqref{eq:ambient-constant} for $G_0$ and, since $z<0$, the lower
bound in \eqref{eq:ambient-linear-bounds} for $G_1$.
By \eqref{eq:ambient-scale},
\[
 \frac{5\bar f}{n\rho^2}z^2\leq\frac5n(2-k)^3\tau^2(1-\tau).
\]
To combine this term with those in $\frac1n$ and $\frac1{n+4}$ from
\eqref{eq:ambient-quadratic} and \eqref{eq:ambient-linear-bounds}, note that
\[
 5(2-k)^2\tau-\frac{11}2\leq5(3-k)(1-k)
 \leq\frac{36n}{n+4}(1-k).
\]
Since $\tau=\tau^2+\tau(1-\tau)$, $3k-2\geq0$ and $n\geq5$, we have
\[
\begin{aligned}
 &\left(\frac{25}{2n}+\frac9{n+4}\right)(2-k)^2\tau^2
 -\left(\frac{11}{2n}+\frac{36(1-k)}{n+4}\right)(2-k)\tau
 +\frac5n(2-k)^3\tau^2(1-\tau)\\
 \leq&(2-k)\left(\frac{39-25k}{2n}+\frac{9(3k-2)}{n+4}\right)\tau^2
 \leq(2-k)\left(\frac{12}5-\frac{1-k}2\right)\tau^2 .
\end{aligned}
\]
Combining \eqref{eq:ambient-full-comparison}, \eqref{eq:ambient-quadratic}
and \eqref{eq:ambient-linear-bounds}--\eqref{eq:ambient-negative-squares}
with the preceding estimates and using
\[
 \tau=\tau^2+\tau(1-\tau),\qquad 1=(1-\tau)^2+2\tau(1-\tau)+\tau^2,
\]
we obtain
\[
\begin{aligned}
 0<{}&\left[-\frac{31}{100}+\frac52nH^2-\frac{563}{20}(1-k)\right](1-\tau)^2\\
 &+\left[-\frac{23}{100}+\frac54(3k-2)nH^2
    -(1-k)\left(\frac{4033}{200}-\frac{657}{40}(1-k)\right)\right]\tau(1-\tau)\\
 &+\left[-\frac65-\frac54(4-3k)nH^2
    +(1-k)\left(-\frac{427}{200}+\frac{753}{40}(1-k)-7(1-k)^2\right)\right]\tau^2 .
\end{aligned}
\]
By monotonicity in $1-k$ on $[0,\frac13]$,
\[
 -\frac{427}{200}+\frac{753}{40}(1-k)-7(1-k)^2
 \leq\frac{1513}{450}<\frac{27}8 .
\]
Since $nH^2\leq\frac19$ and $0<\tau<1$, we obtain
\[
 0<-\frac{29}{900}(1-\tau)^2-\frac{41}{450}\tau(1-\tau)-\frac3{40}\tau^2<0 .
\]
Both cases contradict \eqref{eq:ambient-full-comparison}.
\end{proof}

\section{Proofs of the main theorems}
\label{sec:sqrt-product-rigidity}

\begin{proof}[Proof of Theorems~\ref{thm:main} and~\ref{thm:torus-rigidity}]
We first prove Theorem~\ref{thm:torus-rigidity}. Assume
\eqref{eq:torus-main-assumptions}. For $n=2,3$, the conclusion follows
from Lemma~\ref{lem:lowdim}, since $\frac1{3\sqrt n}<\frac2n$.
For $n=4$, it follows from Lemma~\ref{lem:D3-initial}.

Let $n\geq5$. If $\rho^2=n$, then $M$ is a Willmore torus by
Lemma~\ref{lem:lower-equality}. Suppose now that $\rho^2>n$.
By Lemma~\ref{lem:D3-initial}, $\frac53n<\rho^2\leq2n$.
Proposition~\ref{prop:ambient-gap} excludes $H\ne0$.
Lemma~\ref{lem:minimal-upper-equality} then gives
$\rho^2=2n$ and the asserted Cartan classification.

Under \eqref{eq:gamma}, Theorem~\ref{thm:torus-rigidity} applies since
$\frac1{3n}\leq\frac1{3\sqrt n}$. By \eqref{eq:product-mean-curvature},
every unbalanced Willmore torus satisfies $|H|>\frac2n>\frac1{3n}$.
Thus only the balanced torus can occur at $\rho^2=n$, and $H=0$
at both endpoints, as claimed in Theorem~\ref{thm:main}.

Conversely, the balanced Willmore tori and the minimal Cartan
hypersurfaces have constant principal curvatures and satisfy
$H=\tr h^3=0$, with $\rho^2=n$ and $\rho^2=2n$, respectively.
Both families therefore satisfy the hypotheses of Theorem~\ref{thm:main}
by the Gauss equation and \eqref{eq:willmore-reduced}.
\end{proof}

\begin{proposition}\label{prop:dimension-sharpness}
Let $n\geq3$ and $\Gamma_n>0$. Suppose that the conclusion $H=0$ in
Theorem~\ref{thm:main} remains valid when the bound
$|H|\leq\frac1{3n}$ in \eqref{eq:gamma} is replaced by
$|H|\leq\Gamma_n$. Then
\begin{equation}\label{eq:necessary-torus-threshold}
 \Gamma_n<
 \begin{cases}
  \frac{2}{\sqrt{n^2-1}},&n\text{ odd},\\
  \frac{4}{\sqrt{n^2-4}},&n\text{ even}.
 \end{cases}
\end{equation}
Thus the order $n^{-1}$ in Theorem~\ref{thm:main} is optimal
for the conclusion $H=0$.
\end{proposition}
\begin{proof}
For each product in \eqref{eq:willmore-products}, the principal curvatures
in the proof of Lemma~\ref{lem:lower-equality} give $h^2=I+Hh$. Hence
$\rho^2=n$ and $\tr h^3=nH+HS=2HS-nH^3$, so the product is Willmore
by \eqref{eq:willmore-reduced}. By \eqref{eq:product-mean-curvature},
\[
 |H|=\frac{2|2m-n|}{\sqrt{n^2-(2m-n)^2}}.
\]
The right-hand side increases with $|2m-n|$, whose least positive value
is $1$ for odd $n$ and $2$ for even $n$. In each case, $\Gamma_n$
must be strictly less than the minimum of $|H|$ over the unbalanced
tori. This gives \eqref{eq:necessary-torus-threshold}.
The two bounds are asymptotic to $\frac2n$ and $\frac4n$, respectively.
\end{proof}

By \eqref{eq:product-mean-curvature}, a Willmore torus $W_{m,n-m}$
satisfies \eqref{eq:torus-main-assumptions} if and only if
\[
 (36n+1)(2m-n)^2\leq n^2 .
\]
Using the least positive values of $|2m-n|$ from the proof of
Proposition~\ref{prop:dimension-sharpness}, we conclude that
Theorem~\ref{thm:torus-rigidity} admits nonminimal Willmore tori
precisely for odd $n\geq37$ and even $n\geq146$.

\section{A counterexample to Conjecture \ref{L-Z}}
\label{sec:counterexample}

\begin{proposition}\label{prop:counterexample}
There exists a closed isoparametric Willmore hypersurface
$M^{24}\subset\Sn^{25}$ with four distinct principal curvatures of
multiplicities $1,11,1,11$ satisfying
\[
 40<\rho^2<48.
\]
In particular, Conjecture~\ref{L-Z} fails even under the CMC assumption.
\end{proposition}

\begin{proof}
Consider Nomizu's family~\cite{Nomizu73} of closed isoparametric
hypersurfaces in $\Sn^{25}$. Choose the unit normal so that the
principal curvatures in decreasing order have multiplicities
$1,11,1,11$. By the parallel hypersurface formula and M\"unzner's
theorem~\cite[Corollary~1, Remark~5 and Theorem~13]{CR25}, the smallest
principal angle ranges over $(0,\frac\pi4)$ and successive angles
differ by $\frac\pi4$. Thus for every $\lambda>1$ the family
contains a hypersurface with principal curvatures
\[
 \lambda,\qquad \frac{\lambda-1}{\lambda+1},\qquad
 -\frac1\lambda,\qquad -\frac{\lambda+1}{\lambda-1}.
\]

Following Li~\cite[(5.3)--(5.4)]{Li01}, set $x=(\lambda-\frac1\lambda)^2$.
The first and third curvatures have sum $\sqrt x$, the other two
have sum $-\frac4{\sqrt x}$, and both pairs have product $-1$.
Hence
\[
\begin{aligned}
 24H&=\frac{x-44}{\sqrt x},\qquad S=24+x+\frac{176}{x},\\
 \tr h^3&=x^{\frac32}-\frac{704}{x^{\frac32}}
             +\frac{3(x-44)}{\sqrt x}.
\end{aligned}
\]
The Gauss equation gives constant scalar curvature. Since $H$ and
$\rho^2>0$ are constant, the Willmore equation
\eqref{eq:willmore-equation} is equivalent to
\eqref{eq:willmore-reduced}. We obtain
\[
 \tr h^3-2HS+24H^3
 =\frac{(x+4)(529x^2+440x-29744)}{576x^{\frac32}}.
\]
The quadratic factor takes the values $-743$ and $7632$ at $7$ and
$8$, respectively. Since $x$ ranges over $(0,\infty)$, we may choose
$\lambda$ so that $x$ is the unique positive root of this quadratic.
The corresponding hypersurface is Willmore, $7<x<8$, and
\[
 \rho^2=S-24H^2=\frac1{24}\left(23x+664+\frac{2288}{x}\right).
\]
Since $23-\frac{2288}{x^2}<0$ on $[7,8]$, it follows that
\[
 40<\frac{189}{4}<\rho^2<48-\frac1{168}<48.\qedhere
\]
\end{proof}

\bigskip
\noindent\textbf{AI Disclosure.}\enspace
The author used ChatGPT to assist with checking algebraic computations, such as determining the signs of certain polynomials in the proofs of Lemma~\ref{lem:ambient-eigenvalue} and Proposition \ref{prop:ambient-gap},  
and with comparing the estimates obtained with different choices of
coefficients. The author independently verified the calculations
and proofs and takes full responsibility for the final text.

\end{document}